\documentclass[12pt,a4paper]{article}
\usepackage[utf8]{inputenc}
\usepackage[english]{babel}
\usepackage[a4paper,margin=1in]{geometry}
\usepackage{tikz}
\usetikzlibrary{arrows.meta,positioning,fit,calc,backgrounds,patterns}
\usepackage{amsmath,amssymb,amsthm,mathtools,bm}
\usepackage{siunitx}
\usepackage{booktabs,tabularx,longtable,multirow,array}
\usepackage{graphicx}
\usepackage{float}
\usepackage{placeins}
\usepackage{adjustbox}
\usepackage{newunicodechar}
\newunicodechar{₂}{$_2$}
\usepackage[round,authoryear]{natbib} 
\usepackage{pdflscape}
\usepackage[ruled,vlined]{algorithm2e}
\usepackage[font=small,labelfont=bf,justification=centering]{caption}
\usepackage{subcaption}
\usepackage[dvipsnames]{xcolor} 
\usepackage{soul}
\sethlcolor{lightgray}
\usepackage{pgfplots}
\pgfplotsset{compat=1.18}
\usepackage{pgfplotstable}
\tikzstyle{block} = [draw,rectangle,thick,minimum height=2em,minimum width=2em,fill=green!10!white]

\usepackage{enumitem}
\usepackage{authblk}
\usepackage{pifont} 

\usepackage[normalem]{ulem}
\usepackage{url}
\usepackage{setspace}
\usepackage{hyperref}
\providecommand{\doi}[1]{\href{https://doi.org/#1}{\nolinkurl{https://doi.org/#1}}}
\hypersetup{colorlinks=true,linkcolor=blue,citecolor=blue,urlcolor=blue}
\usepackage{attachfile}

\title{\Large Stochastic, Robust, and Distributionally Robust Optimization for Urban Air Mobility Systems}
 
\author{Hossein Mirzaee\thanks{Corresponding Author}\\ 
\small University of British Columbia, Vancouver, British Columbia, Canada\\
\small \texttt{hossein.mirzaee@ubc.ca} $\mid$ \texttt{hosseinmirzaee93@gmail.com}}

\date{\vspace{-1.5cm}}

\begin{document}

\maketitle

\begin{abstract} \noindent Urban air mobility requires capital commitments long before the conditions
governing operations are known. Fleets are sized, vertiports sited, and
charging capacity installed years ahead of any operating record, under demand
that cannot be observed, weather that resolves only hours in advance, and
energy consumption that depends on missions not yet flown. Deterministic
optimization handles this poorly, because it drives solutions to the boundary
of the feasible region and leaves no operational slack. This chapter develops
stochastic programming, robust optimization, and distributionally robust
optimization as three answers to a single question. Each is presented as a
specialization of one two-stage template the frameworks differing principally in how second-stage cost is aggregated over uncertainty, so that models built under one framework can be converted to another without being rebuilt. The chapter classifies the sources of uncertainty specific to urban air mobility,
separates here-and-now from wait-and-see decisions, develops the formulations
with their tractable counterparts, and defines the reliability and tail-risk
measures needed to compare them. The frameworks are then applied to one
multi-vertiport fleet planning instance solved several ways, with conservatism
parameters selected on one held-out sample and performance reported on
another. Expected cost separates the plans by about eight percent, while the
probability of missing a service target ranges from no observed failures to
nearly a quarter of realizations. Most of that reliability proves reachable by
changing the objective rather than the framework, since a modest weight on
conditional value at risk reduces the failure rate sixfold for roughly one
percent more cost. Reliability, not average cost, is what distinguishes
uncertainty-aware planning from deterministic planning, and the appropriate
output of such a study is a cost--reliability frontier rather than a single
recommended plan.
\end{abstract}
 
\vspace{2mm}

\section{Introduction}
\label{sec:introduction}
 
Urban air mobility (UAM) refers to the use of small, typically electric aircraft to move passengers and cargo within and around metropolitan areas. Proposed services range from airport shuttles and intra-city passenger flights to medical transport and parcel delivery by uncrewed aerial vehicles \citep{garrow2021urban, rajendran2020air}. Research on the subject now
spans infrastructure development, airspace management, and service
optimization, and reviews of it identify a set of open questions that remain
unresolved ahead of commercialization \citep{zhao2026planning}. What makes UAM unique when compared to traditional aviation is not just the technology that drives it but also the operational context, which includes short flights, urban demand patterns, lack of ground infrastructure apart from vertiports, and aircraft that operate within a range based on their battery life, not fuel.
 
It is due to these aspects that UAM becomes more of a planning issue before becoming an engineering one. There needs to be a decision on the number of aircraft in the fleet, their landing places, the chargers, and even scheduling, all of which must be settled long before the operating environment is known. Optimization models are therefore the appropriate tool in making these decisions. The difficulty arises in the sense that the input parameters to these models are rarely known with certainty.
 
\subsection{Uncertainty in UAM planning and operations}
\label{subsec:uncertainty-in-uam}
 
Passenger demand for an unbuilt service cannot be observed, only forecast  \citep{coppola2025urban}. Wind and visibility conditions determine whether a flight can depart at all, and forecasts degrade sharply beyond a few hours, so the airspace available for operations is itself a quantity that must be predicted rather than assumed \citep{murcca2021identification}. Travel times depend on airspace congestion and vertiport queues that emerge from the collective behavior of operators. Energy consumption varies with payload, ambient temperature, and the state of health of an ageing battery, and depends jointly on aircraft weight and the dynamics of the motor and battery rather than on a single rated figure \citep{li2025energy}.  Vertiports and chargers fail.
 
Each of these is subject to uncertainty in its own unique way. Some are truly random, and, at least to some extent, can be described by a probability distribution based on the available data. Others, on the other hand, are bounded, but do not follow any probability distributions, meaning that while the operator can tell that the flight time is in the range of eight to fourteen minutes, there is no way of attaching any meaningful probabilities to these numbers. The third group stands between the two, where limited data support a distributional estimate that is itself unreliable. This distinction is not merely descriptive: it determines which optimization framework is appropriate, a point developed throughout this chapter.
 
\subsection{Strategic, tactical, and operational decision levels}
\label{subsec:decision-levels}
 
UAM decisions necessarily segregate into planning horizons, with the horizon setting the boundaries of uncertainty that need to be considered. Strategic decisions decide on the physical system: how many vertiports there will be, how many planes will be bought and the installed charging capacity \citep{gottschalg2026vertiport}. These decisions are fixed for several years and cannot be changed should actual demand turn out to differ from forecasts.

Tactical decisions allocate the fixed system over a period of weeks or days. Planes are allocated to bases, crew schedules and maintenance schedules are made and a schedule is released. Some flexibility still exists at this stage, but the fleet and infrastructure are fixed, which is the reason why fleet decisions of configurational and operational nature are nowadays being optimized jointly, not sequentially \citep{husemann2024analysis}.

Operational decisions are based on circumstances: assigning an aircraft to serve, routing around unfavorable weather conditions, postponing a charging process, reallocating passengers after a cancellation and so forth. In this context, the uncertainty becomes mostly resolved, while the decision is a response to the circumstances occurred.

These three levels of planning are interconnected. If the strategic plan allows no operational flexibility, then failure becomes inevitable once the conditions do not meet forecasts, while any unused operational flexibility translates into an unnecessary expense of capital. The models that consider each level separately cannot reflect this trade-off.
 
\subsection{The deterministic baseline and its limitations}
\label{subsec:deterministic-baseline}
 
The standard starting point replaces every uncertain parameter with a
point estimate, usually a mean or a forecast, and solves the resulting
deterministic program. The approach is computationally convenient and
often yields useful structural insight.
 
Its weakness is systematic rather than incidental. A deterministic
solution is optimal for exactly one realization of the uncertain
parameters and is under no obligation to remain feasible for any other.
Because optimization drives solutions toward the boundary of the feasible
region, the resulting plan typically leaves no margin: a fleet sized to
mean demand is short whenever demand exceeds the mean, and a schedule
built on mean flight times fails as soon as headwinds appear. The
deterministic optimum therefore reports a cost that the system will not
actually achieve, and the gap is not random noise but a consistent
optimistic bias \citep{birge1997introduction}.
 
Recognizing this bias is what motivates the three frameworks treated here.
Stochastic programming retains a probabilistic description of uncertainty
and optimizes expected performance \citep{birge1997introduction}. Robust optimization abandons probabilities and protects against the worst case within a specified set \citep{mirzaee2023robust}. Distributionally robust optimization occupies the middle ground, working with a family of distributions consistent with limited data \citep{mohajerin2018data}. None of the three is new; what is new is the setting, and Section~\ref{sec:sources} explains why UAM exercises all three rather than any one of them.
 
\subsection{Scope and organization}
\label{subsec:scope}
 
The chapter moves from uncertainty to models to computation. Sections~\ref{sec:sources} and~\ref{sec:decision-structure} classify the sources of uncertainty in UAM systems and set out the two-stage decision
template that every later formulation specializes.
Sections~\ref{sec:sp}--\ref{sec:dro} develop stochastic, robust, and
distributionally robust optimization in turn; Sections~\ref{sec:reliability} and~\ref{sec:computation} cover evaluation measures and solution methods. Section~\ref{sec:case-study} applies all of the models to one fleet-planning instance, and Section~\ref{sec:comparison} and the summary draw the  comparison together and identify open problems.

\section{Sources of Uncertainty in UAM Systems}
\label{sec:sources}
 
Uncertainty in UAM systems is not a single quantity. It enters through
demand, weather, travel times, energy consumption, and infrastructure
availability, and these differ in how much data is available, how fast they
resolve, and whether a probability distribution can reasonably be attached
to them. The classification below is used throughout the chapter, because
the character of an uncertain parameter is what determines which modeling
framework suits it.
 
\subsection{Demand uncertainty}
\label{subsec:demand-uncertainty}
 
Demand is the hardest parameter in UAM planning, for a reason specific to a
service that does not yet exist: there is no operating history to estimate
from. Forecasts rest on stated-preference surveys and mode-choice models
rather than observed ridership, and stated intentions are an imperfect guide
to behavior once a service is priced and running
\citep{coppola2025urban,long2023demand}.
 
The dispersion across published forecasts shows how wide the resulting
uncertainty is. Across the literature, UAM is typically found attractive to
fewer than five percent of travelers, with some estimates below one percent
\citep{coppola2025urban}. Yet segment-level estimates run far higher: a modal
share of seventy-one percent has been reported for high-income households in
Northern California \citep{rimjha2021commuter}. Forecasts also depend heavily
on assumptions that are themselves unsettled, particularly fares and the
number of vertiports in operation, which makes comparison between studies
difficult \citep{coppola2025urban}.
 
Demand is also unstable in space and time. Access and egress times to
vertiports shape choice probabilities sharply, with demand falling toward
zero once access time exceeds roughly twenty minutes
\citep{coppola2025urban}. A vertiport network therefore concentrates demand at
a few locations and at a few hours, which is what produces the directional
peaks that fleet planning must absorb.
 
\subsection{Weather and environmental uncertainty}
\label{subsec:weather-uncertainty}
 
Weather constrains UAM more tightly than conventional aviation, because
small electric aircraft operate at low altitude in built environments where
wind fields are shaped by buildings. Wind and gust conditions determine
whether a departure is permitted, and how much separation must be maintained
between aircraft when it is.
 
The operational consequences are substantial. A decade of METAR wind and
gust observations at candidate vertiport sites in Hamburg and Munich,
combined with a wind-dependent separation concept, shows performance
degradation concentrated in the first quarter of the year, which accounts
for more than half of annual flight cancellations at both locations
\citep{schweiger2023impact}. Cancellations cluster around midday and early
afternoon rather than spreading evenly across the day. The usable airspace is therefore not a fixed asset but a time-varying one, and identifying and predicting how much of it will be available has become a modeling problem in its own right \citep{murcca2021identification}.
 
Two features of weather uncertainty matter for modeling. It is correlated
across the network, since a wind event affects every aircraft in a
metropolitan area at once, so it cannot be treated as independent noise per
flight. And it resolves on a short horizon: a strategic fleet decision is
made years before the weather is known, while a dispatcher learns it hours
in advance.
 
\subsection{Travel time and congestion uncertainty}
\label{subsec:traveltime-uncertainty}
 
There will be variations in flight times between vertiports due to winds, routes taken, and sequencing that results from conflicting traffic. The binding constraint is usually not the air segment but the vertiport: takeoff and landing pads are few, turnaround occupies a pad, and arriving aircraft must be sequenced into available slots \citep{vascik2018analysis}. As such, because of the unknown nature of the arrival pattern, it is usually scheduled using the rolling-horizon approach \citep{kleinbekman2020rolling}.

The congestion delays are endogenous and as such differ from meteorology delays. They are created through the scheduling decision made collectively and not externally imposed. As a result, an added flight schedule will change the delay distribution which was used to optimize the schedule. Capacity against which the congestion delays are measured is uncertain and needs to be reserved ahead of time. In conventional air traffic management, how much capacity to provide for an airspace is decided weeks or months ahead of the day of operation, under both uncertain demand and variability in the capacity actually delivered, with weather a principal cause of the latter \citep{kunnen2023cross}. UAM inherits this structure at a smaller scale, with vertiport pads and corridor capacity in place of sectors and controller hours.
 
\subsection{Battery, energy, and charging uncertainty}
\label{subsec:energy-uncertainty}
 
Energy use per mile is not an intrinsic property of a particular airplane. It is very dependent on the mission profile, as take-off, landing, and hover require more energy per distance unit compared to cruise; hence, energy use per mile is proportional to the fraction of vertical flying and falls with the increase of the cruise segment length. Depending on eVTOL model and usage, estimated energy consumption is within a range of $130$ to $1{,}200$ watt-hours per passenger mile \citep{sripad2021promise}. More accurate models explain this variation as a combination of effects related to weight of an aircraft and motors, batteries rather than any single value \citep{li2025energy}. As a result, a short urban flight and a long-distance one performed by the same aircraft will require a different amount of energy from the same battery.

The second aspect of uncertainty comes from the capabilities of a battery. Both rechargeability and lifetime performance of batteries are unknown for this kind of airplanes and are generally neglected in design studies. so published performance figures are closer to an end-of-life minimum than to a lifetime average \citep{sripad2021promise}. The reason for such choice can be the same as for sizing capacity for maximum range with additional reserve and not for the nominal mission \citep{sripad2021promise}. One of the constraints in such cases is power rather than energy, because an airplane should have enough power for landing even if the battery is depleted or deteriorated. The condition at which a landing power pulse can be made depends on the current battery temperature and age. and ignoring degradation when setting the reserve bound materially reduces the charge usable for nominal flight \citep{hatherall2024novel}.

Another source of uncertainty is charging. The landing of a plane with lower than anticipated battery charge level means that the time of using the charger will be higher and the plane will displace another plane in the process. It is another factor that causes the propagation of energy uncertainty into availability constraints discussed in Section ~\ref{sec:case-study}. Batteries degrade with usage, thus the maximum range of a plane in its later years of operation is less than the designed one.
 
\subsection{Infrastructure outages and operational disruptions}
\label{subsec:disruption-uncertainty}
 
The final category is discrete rather than continuous. A vertiport may close
for maintenance or an incident, a charger may fail, an aircraft may be grounded. These events are rare individually, and severe when they occur,
because a UAM network has few nodes and the loss of one removes a large share of capacity. Vertiport siting and capacity have accordingly received sustained attention as the binding infrastructure constraint on UAM deployment \citep{brunelli2023new}, and the throughput of an individual facility depends on pad count, turnaround procedures, and separation requirements rather than on land area alone \citep{schweiger2022urban}.
 
Rare high-consequence events are poorly served by expected-value reasoning.
A disruption that occurs in one percent of periods contributes little to
average cost while dominating the worst outcomes, which is an argument for
the tail-risk measures introduced in Section~\ref{sec:reliability} rather
than for larger scenario sets.
 
\subsection{Implications for model choice}
\label{subsec:uncertainty-implications}
 
Three properties separate these categories. The first is data availability:
travel times and energy consumption can be estimated from operational
records once a service runs, while demand for an unlaunched service cannot.
The second is whether a distribution is credible, as opposed to a range: an
operator may know that a flight takes between eight and fourteen minutes
without being able to assign probabilities within that interval. The third
is timing, meaning how much uncertainty has resolved by the time each
decision is taken.
 
These properties map onto the frameworks that follow. Stochastic programming
suits parameters with enough data to support a distribution \citep{mirzaee2024comparing}. Robust optimization suits parameters known only within bounds, and asks for a set rather than a law \citep{ben2009robust}. Distributionally robust optimization suits the common intermediate case, where a distribution has been estimated but from too few observations to be trusted \citep{mohajerin2018data}. The decision structure that all three share is set out next.

\section{Decision Structure under Uncertainty}
\label{sec:decision-structure}
 
The frameworks in this chapter differ in how they describe uncertainty, but
they share a decision structure. Some choices must be made before anything is
observed, and others are made once conditions are known. Separating the two
is what makes a model under uncertainty different from a deterministic model
with pessimistic inputs, and it is the step at which most of the modeling
work happens.
 
\subsection{Here-and-now decisions}
\label{subsec:here-and-now}
 
Here-and-now decisions are committed before the uncertain parameters are
revealed, and they cannot be revised once the realization is known. In UAM
these are the decisions that create physical capacity: where to build vertiports, how many landing pads and chargers to install at each, how large
a fleet to acquire, and where to base it at the start of an operating period \citep{gottschalg2026vertiport}. Vertiport siting alone has generated a
substantial literature, reflecting both its cost and its irreversibility \citep{brunelli2023new}, and the number, location, and capacity of facilities are increasingly treated as a single joint decision rather than as separate ones \citep{kai2022vertiport}.
 
Two properties make these decisions difficult. They are expensive to reverse,
since infrastructure and aircraft are long-lived assets, and they are taken
at the point of greatest ignorance, often years before the demand they serve
can be observed. A here-and-now decision must therefore perform acceptably
across the whole range of conditions that may follow, not merely under the
forecast.
 
\subsection{Wait-and-see decisions and recourse}
\label{subsec:wait-and-see}
 
Wait-and-see decisions are taken after the uncertainty has resolved, and may
depend on what was observed. In UAM these are operational: which flights to
dispatch, how to sequence arrivals, when to recharge, whether to reposition
an aircraft empty, and which requests to decline when capacity is short.
 
Such decisions are called recourse, because they correct a first-stage plan
that turns out to be imperfect \citep{birge1997introduction}. Recourse is
what makes a first-stage decision evaluable: a fleet is not good or bad in
itself, only in terms of how well the operation that follows can use it.
Modeling recourse explicitly is also what prevents the double counting that
arises when planners inflate every input to be safe, since a well-designed
second stage already absorbs part of the variation.
 
Table~\ref{tab:decision-stages} places the main UAM decisions in the two
stages.
 
\begin{table}[htbp]
\centering
\caption{Decision stages in UAM planning and operations}
\label{tab:decision-stages}
\begin{tabular}{lll}
\hline\noalign{\smallskip}
Decision & Stage & Typical horizon \\
\noalign{\smallskip}\hline\noalign{\smallskip}
Vertiport location and size      & Here-and-now & Years \\
Charger installation             & Here-and-now & Years \\
Fleet size and composition       & Here-and-now & Years \\
Aircraft basing at period start  & Here-and-now & Days to weeks \\
Baseline timetable               & Here-and-now & Days \\
Flight dispatch                  & Wait-and-see & Minutes \\
Arrival sequencing               & Wait-and-see & Minutes \\
Recharging                       & Wait-and-see & Minutes \\
Empty repositioning              & Wait-and-see & Minutes \\
Accepting or declining a request & Wait-and-see & Minutes \\
\noalign{\smallskip}\hline
\end{tabular}
\end{table}
 
The boundary is not fixed by the decision itself but by the information
available when it is taken. A timetable published a day ahead is a
here-and-now decision with respect to weather on the day, and a wait-and-see
decision with respect to the fleet acquired years earlier. Multi-stage models
extend the same logic to several observation points, at the cost of a problem
that grows quickly in size.
 
\subsection{A two-stage template for UAM problems}
\label{subsec:two-stage-template}
 
Write $\mathbf{h}$ for the here-and-now decision, constrained to a set
$\mathcal{H}$, and $\bm{\xi}$ for the uncertain parameters. Once $\bm{\xi}$
is observed, a wait-and-see decision $\mathbf{w}$ is chosen at minimum cost.
The value of the second stage is
 
\begin{equation}
Q(\mathbf{h}, \bm{\xi}) \;=\;
\min_{\mathbf{w} \,\in\, \mathcal{W}(\mathbf{h},\bm{\xi})}
\; q^{\top}\mathbf{w},
\label{eq:recourse-value}
\end{equation}
 
where $\mathcal{W}(\mathbf{h},\bm{\xi})$ collects the operational constraints
and $q$ the operating costs. The full problem chooses $\mathbf{h}$ to
minimize its own cost plus the cost of the operation it implies,
 
\begin{equation}
\min_{\mathbf{h} \,\in\, \mathcal{H}} \;\;
C(\mathbf{h}) \;+\; \Phi\bigl[\, Q(\mathbf{h}, \bm{\xi}) \,\bigr].
\label{eq:general-template}
\end{equation}
 
The operator $\Phi$ is the only part of~\eqref{eq:general-template} that the
three frameworks dispute. Stochastic programming sets
$\Phi[\cdot] = \mathbb{E}_{\mathbb{P}}[\cdot]$ under an assumed distribution
$\mathbb{P}$. Robust optimization sets
$\Phi[\cdot] = \sup_{\bm{\xi} \in \mathcal{U}}[\cdot]$ over an uncertainty
set $\mathcal{U}$, discarding probabilities entirely. Distributionally robust
optimization sets
$\Phi[\cdot] = \sup_{\mathbb{P} \in \mathcal{B}} \mathbb{E}_{\mathbb{P}}[\cdot]$
over a family $\mathcal{B}$ of candidate distributions. Risk-averse variants
replace the expectation with a risk measure, as
Section~\ref{sec:reliability} describes.
 
Reading the three frameworks as three choices of $\Phi$ has a practical
consequence. The constraint set $\mathcal{W}$, the cost vector $q$, and the
first-stage feasible set $\mathcal{H}$ are shared, so a model built for one
framework can be converted to another by changing how the second-stage cost
is aggregated, without rebuilding the formulation. The case study in
Section~\ref{sec:case-study} does exactly this: one instance, one constraint
set, four choices of $\Phi$.

\section{Stochastic Programming for UAM Systems}
\label{sec:sp}
 
Stochastic programming is the branch of~\eqref{eq:general-template} that
takes $\Phi$ to be an expectation. A probability distribution $\mathbb{P}$ is
assumed for the uncertain parameters, and the here-and-now decision is chosen
to minimize its own cost plus the average cost of the operation that follows,
 
\begin{equation}
\min_{\mathbf{h} \,\in\, \mathcal{H}} \;\;
C(\mathbf{h}) \;+\; \mathbb{E}_{\mathbb{P}}\bigl[\, Q(\mathbf{h}, \bm{\xi}) \,\bigr].
\label{eq:sp-general}
\end{equation}
 
The appeal of this formulation is that it produces a decision calibrated to
the whole distribution rather than to a single forecast, and that the
resulting model inherits the structure of the deterministic problem. Its
limitation is equally clear: the answer is only as good as $\mathbb{P}$, and
for a service without operating history that distribution is itself an
estimate. The frameworks in Sections~\ref{sec:ro} and~\ref{sec:dro} respond to
that limitation, and both are easier to read once the stochastic model is in
place.
 
\subsection{Scenario representation and the two-stage model}
\label{subsec:sp-two-stage}
 
The expectation in~\eqref{eq:sp-general} is rarely available in closed form,
because $Q$ is defined by an optimization problem rather than a formula. The
standard remedy replaces $\mathbb{P}$ by a finite set of scenarios
$\bm{\xi}^{1},\dots,\bm{\xi}^{N}$ with probabilities $p_{k}$, giving the
extensive form
 
\begin{equation}
\min_{\mathbf{h} \,\in\, \mathcal{H},\; \mathbf{w}^{1},\dots,\mathbf{w}^{N}}
\;\; C(\mathbf{h}) \;+\; \sum_{k=1}^{N} p_{k}\, q^{\top}\mathbf{w}^{k}
\qquad \text{s.t.} \qquad
\mathbf{w}^{k} \in \mathcal{W}(\mathbf{h}, \bm{\xi}^{k}) \;\;\; \forall k.
\label{eq:sp-extensive}
\end{equation}
 
A separate copy of the second-stage variables is created for each scenario,
while $\mathbf{h}$ is shared across all of them. That sharing is the whole
content of the model: the first-stage decision cannot depend on which scenario
materializes, which is precisely the non-anticipativity that distinguishes a
stochastic program from a collection of deterministic ones
\citep{birge1997introduction}.
 
The mapping onto UAM planning is direct. In a recent airport-shuttle study,
the first stage fixes the number of eVTOLs and the number and location of
vertiports under uncertain demand, and the second stage optimizes the
operation of the chosen network once a demand scenario is realized
\citep{gottschalg2026vertiport}. The same two-level logic appears in vertiport
network models that treat strategic deployment, tactical operations, and
passenger demand as interdependent rather than as separable design steps
\citep{kai2022vertiport}, and in fleet studies that optimize configurational
and operational decisions jointly rather than fixing the fleet before
scheduling it \citep{husemann2024analysis}. Related aviation problems share
the structure: airspace capacity provision has been modeled as a two-stage
problem in which capacity is committed under uncertain demand and the routing
of traffic is resolved afterwards \citep{kunnen2023cross}.
 
One qualification matters for UAM specifically, and it constrains how freely
\eqref{eq:sp-extensive} may be applied. Two-stage recourse presumes that the
second-stage decision may be taken after the uncertainty is observed. Public
infrastructure planning does not always allow this: siting and allocation
decisions may both be committed in advance of any observation, under
regulatory deadlines and budget cycles, in which case the appropriate model is
a single-stage program with sequential decision layers rather than a recourse
problem \citep{guo2025planning}. Whether a decision is genuinely wait-and-see
is an institutional question as much as a temporal one, and getting it wrong
makes a plan look more adaptable than it is.
 
Where the scenarios come from matters as much as how many there are. Three
approaches recur in UAM applications. Historical resampling draws directly
from observed operating data, which is available for travel times and energy
consumption but not for the demand of an unlaunched service. Parametric
sampling fits a distribution and draws from it, as the case study in
Section~\ref{sec:case-study} does with a lognormal demand model, and is the
practical choice when only summary statistics are credible. Behavioral
sampling generates demand endogenously by embedding a discrete choice model
inside the optimization loop and drawing mode choices by Monte Carlo, so that
each candidate network produces its own demand realizations
\citep{guo2025planning}. The third approach is attractive precisely because
UAM demand depends on the infrastructure being planned, but it couples the
scenario set to the decision and raises the cost of every evaluation.
 
When scenarios are drawn by sampling, the resulting model is a sample average
approximation, and its optimal value is a random variable. Two consequences
follow for modeling practice. The in-sample objective is optimistically
biased, because the first-stage decision has been fitted to the particular
sample drawn, so reporting it as the expected cost overstates performance. And
the bias shrinks slowly, so a decision obtained from a few dozen scenarios
should be validated on a separate set of realizations rather than judged by
the objective it was optimized against. Section~\ref{sec:computation} treats
sample sizing and scenario reduction as computational questions;
Section~\ref{sec:case-study} quantifies the bias on a UAM instance.
 
Two diagnostics are standard and worth computing whenever a stochastic model
is built \citep{birge1997introduction}. The expected value of perfect
information is the gap between the stochastic optimum and the average cost
attainable if each realization were known in advance, and it bounds what any
forecasting improvement could be worth. The value of the stochastic solution
is the gap between the stochastic solution and the deterministic one evaluated
fairly, under the same distribution, and it measures what modeling uncertainty
actually bought. Both are reported for the UAM instance in
Section~\ref{subsec:cs-results}, where they turn out to be small even though
the reliability differences between models are large.
 
\subsection{Multistage models and rolling-horizon operation}
\label{subsec:sp-multistage}
 
The two-stage split is a simplification. Real UAM operation observes
uncertainty repeatedly: demand for the next half hour becomes clear before
demand for the hour after, and a weather update arrives between one departure
and the next. A multistage model represents this by indexing decisions to
stages $t = 1,\dots,T$ and requiring each to depend only on information
available at that stage,
 
\begin{equation}
\min_{\mathbf{h}_{1}} \; C_{1}(\mathbf{h}_{1}) + \mathbb{E}\Bigl[
\min_{\mathbf{h}_{2}} \; C_{2}(\mathbf{h}_{2}, \bm{\xi}_{1}) + \mathbb{E}\bigl[
\;\cdots\; + \mathbb{E}\bigl[ \min_{\mathbf{h}_{T}} C_{T}(\mathbf{h}_{T}, \bm{\xi}_{T-1}) \bigr]
\bigr] \Bigr].
\label{eq:sp-multistage}
\end{equation}
 
The nesting in~\eqref{eq:sp-multistage} is what makes multistage models
expensive. Represented as a scenario tree with $b$ branches per stage, the
number of leaves grows as $b^{T-1}$, so a model with four branches and six
stages already carries more than a thousand terminal scenarios and a
correspondingly large second stage at every node. The complexity intensifies the already serious problem of creating a deterministic routing model with battery, vertiport, and corridor capacities for eVTOLs being impossible to solve using a commercial solver once there are more than about twenty-five passenger clusters and five aircraft \citep{han2026rolling}.
 
In the case of UAM operations, it does not mean to solve the whole multi-stage problem but to approximate it. Rolling-horizon techniques tackle the short-horizon problem, solve only the first period of decisions, shift the time horizon forward, and re-solve the problem with new data. This is a typical solution for the eVTOL arrivals scheduling problem, where the schedule cannot be created beforehand and requires re-computing at regular intervals due to the arrival stream's unpredictability within the given time constraints \citep{kleinbekman2020rolling}. Similar principles apply to the combination of scheduled and on-demand flights: the existing schedule may be adjusted to include new reservations almost instantly with much less computing effort compared to the creation of a schedule from scratch by solving the problem only for the impacted routes \citep{han2026rolling}.
 
A rolling-horizon scheme still requires a two-stage model at its core, since
each solve must anticipate what happens after the horizon ends. Terminal
conditions matter for this reason. A model that plans only to the end of its
window will drain batteries and strand aircraft at the wrong vertiports
immediately before the boundary, and a terminal value or a state constraint on
the closing distribution of aircraft is needed to prevent it.
 
\subsection{Chance constraints and service guarantees}
\label{subsec:sp-chance}
 
Expectation-based objectives price shortfalls but do not limit them, and this
is a poor match for a service with an obligation to carry passengers who have
booked, or for an investor who cares about the probability of loss rather than
its average. A chance constraint instead requires a condition to hold with a
specified probability. Writing $g(\mathbf{h}, \mathbf{w}, \bm{\xi}) \le 0$ for
the requirement,
 
\begin{equation}
\mathbb{P}\bigl\{\, g(\mathbf{h}, \mathbf{w}, \bm{\xi}) \le 0 \,\bigr\}
\;\ge\; 1 - \eta,
\label{eq:chance-general}
\end{equation}
 
with $\eta$ the tolerated violation probability. Over a finite scenario set,
\eqref{eq:chance-general} is imposed by introducing a binary indicator $v_{k}$
for each scenario and limiting the number that may be violated, which converts
a linear program into a mixed-integer one and is the formulation used in
Section~\ref{subsec:cs-ccp}.
 
The effect on UAM investment decisions can be large. Imposing a value-at-risk
constraint on the profit of an airport-shuttle network, so that the
probability of falling below a threshold stays within a stated bound, cuts the
probability of financial loss from roughly a third under a deterministic
benchmark to under a tenth, at the cost of a smaller fleet and lower average
profit \citep{gottschalg2026vertiport}. That trade is the same one quantified
in Section~\ref{sec:case-study}, in a different currency.
 
Two distinctions govern how such constraints behave. An individual chance
constraint requires each requirement to hold with high probability separately,
while a joint constraint requires all of them to hold together, and the joint
version is both more meaningful for a passenger and substantially harder to
solve. Separately, the guarantee obtained is in-sample: a constraint satisfied
in the required fraction of the scenarios used for optimization need not hold
in the same fraction of future realizations, and with modest sample sizes the
discrepancy is large. The UAM results in Section~\ref{subsec:cs-feasibility}
show a nominal ten percent violation budget producing roughly a quarter of
realizations in violation out of sample. That gap is not a defect of chance
constraints as such but a consequence of treating an estimated distribution as
the true one, which is the problem distributional robustness is designed to
address.

\section{Robust Optimization for UAM Systems}
\label{sec:ro}
 
Robust optimization discards probabilities. Instead of a distribution over
$\bm{\xi}$, it assumes only that the realization lies somewhere in a set
$\mathcal{U}$, and it protects against the worst point of that set. In the
template of Section~\ref{sec:decision-structure} this is
 
\begin{equation}
\min_{\mathbf{h} \,\in\, \mathcal{H}} \;\;
C(\mathbf{h}) \;+\; \sup_{\bm{\xi} \,\in\, \mathcal{U}}
\; Q(\mathbf{h}, \bm{\xi}).
\label{eq:ro-general}
\end{equation}
 
The motivation for UAM is practical rather than philosophical. Several of the
uncertain quantities catalogued in Section~\ref{sec:sources} are known within
bounds but not distributionally: an operator may know that a flight takes
between eight and fourteen minutes, or that a battery loses some fraction of
its rated capacity over its service life, without being able to attach
credible probabilities inside those ranges. Fitting a distribution to such a
parameter invents information. Robust optimization asks only for the range,
and returns a guarantee that holds everywhere inside it
\citep{ben2009robust}.
 
The guarantee comes at two costs that should be stated plainly. It holds only
inside $\mathcal{U}$, so nothing is promised for a realization outside the set,
and the choice of $\mathcal{U}$ therefore carries all the modeling weight that
$\mathbb{P}$ carried in Section~\ref{sec:sp}. And it is a worst-case
guarantee, so the plan pays for an outcome that may be very unlikely.
 
\subsection{Uncertainty sets and the budget of uncertainty}
\label{subsec:ro-sets}
 
Write the uncertain vector in deviation form,
$\xi_{i} = \bar{\xi}_{i} + \zeta_{i}\hat{\xi}_{i}$, where $\bar{\xi}_{i}$ is
the nominal value, $\hat{\xi}_{i}$ a deviation scale, and $\zeta_{i}$ a scaled
perturbation. Three set geometries account for most applications:
 
\begin{align}
\mathcal{U}^{\text{box}}
  &= \bigl\{\, \bm{\zeta} : \lVert \bm{\zeta} \rVert_{\infty} \le 1 \,\bigr\},
  \label{eq:set-box}\\[2pt]
\mathcal{U}^{\text{ell}}
  &= \bigl\{\, \bm{\zeta} : \lVert \bm{\zeta} \rVert_{2} \le \Omega \,\bigr\},
  \label{eq:set-ell}\\[2pt]
\mathcal{U}^{\Gamma}
  &= \bigl\{\, \bm{\zeta} : \lVert \bm{\zeta} \rVert_{\infty} \le 1, \;
     \lVert \bm{\zeta} \rVert_{1} \le \Gamma \,\bigr\}.
  \label{eq:set-budget}
\end{align}
 
The box set~\eqref{eq:set-box} allows every component to deviate to its
extreme at once. It is the most conservative choice and usually the least
realistic: demand on all eight origin--destination pairs in
Section~\ref{sec:case-study} reaching its upper bound in the same half hour is
not a scenario any operator would plan for. The ellipsoidal
set~\eqref{eq:set-ell} penalizes simultaneous large deviations through a
Euclidean norm, which is less conservative but produces a conic rather than a
linear counterpart.
 
Equation~\eqref{eq:set-budget}, the budgeted set first introduced by \citet{bertsimas2004price}, represents the most popular choice in practice. Every component is allowed to vary up to its full range, but the overall deviation is limited by $\Gamma$, meaning that at most $\Gamma$ variables can take their extreme values. The following intuitive interpretation of this parameter applies: it is approximately the number of things allowed to go wrong at once. Setting $\Gamma = 0$ recovers the nominal case and $\Gamma = |\bm{\zeta}|$ the box set, so a single parameter spans the whole range of uncertainty sets. Most importantly, the robust counterpart will still be linear, which is why $\mathcal{U}^{\Gamma}$ is the set used in the case study.

The choice of $\Gamma$ is the true modeling choice, and it should not be done based on intuition but considering the reliability of the system. Section~\ref{sec:case-study} traces the complete curve for a UAM fleet. Increasing $\Gamma$ from three to four moves the fleet from thirteen to seventeen aircraft, reduces the chance of missing a service target from $0.225$ to zero, and increases the expected cost by approximately eight percent. Presenting the whole curve, rather than a single robust solution, is what makes the parameter interpretable.
 
\subsection{The robust counterpart and tractability}
\label{subsec:ro-counterpart}
 
Equation~\eqref{eq:ro-general} contains an inner maximization over a
continuum, so it is not directly solvable. The robust counterpart replaces
that maximization by a finite set of constraints. Consider a single linear
constraint whose coefficients are uncertain,
$\sum_{i} \tilde{a}_{i} h_{i} \le b$ with
$\tilde{a}_{i} = \bar{a}_{i} + \zeta_{i}\hat{a}_{i}$. Requiring it to hold for
all $\bm{\zeta} \in \mathcal{U}^{\Gamma}$ means
 
\begin{equation}
\sum_{i} \bar{a}_{i} h_{i}
\;+\; \max_{\bm{\zeta} \in \mathcal{U}^{\Gamma}}
\sum_{i} \zeta_{i} \hat{a}_{i} h_{i}
\;\le\; b .
\label{eq:ro-inner}
\end{equation}
 
The inner problem is a linear program in $\bm{\zeta}$: choose which $\Gamma$
components to push to their limits. Taking its dual replaces it with a
minimization that merges into the outer problem, giving the protection terms
 
\begin{equation}
\sum_{i} \bar{a}_{i} h_{i}
\;+\; \Gamma\lambda + \sum_{i} \mu_{i} \;\le\; b,
\qquad
\lambda + \mu_{i} \;\ge\; \hat{a}_{i} \lvert h_{i} \rvert,
\qquad
\lambda, \mu_{i} \ge 0 .
\label{eq:ro-counterpart}
\end{equation}
 
The uncertain constraint has become a handful of deterministic ones, at the
cost of one dual variable per uncertain coefficient plus one shared variable
$\lambda$. Problem size grows linearly, and the model remains a linear or
mixed-integer program throughout \citep{bertsimas2004price}. This is the
central practical advantage of robust optimization over the scenario-based
approach of Section~\ref{sec:sp}: no scenario tree, and a size that does not
depend on how finely uncertainty is described.
 
One structural warning applies directly to UAM models. The budget in
\eqref{eq:set-budget} couples components only within a single constraint. If
each uncertain parameter appears in its own separate constraint, the worst
case for each is simply its own extreme, the budget never binds, and
$\mathcal{U}^{\Gamma}$ silently collapses to the box. Per-flight demand
constraints have exactly this structure. The remedy used in
Section~\ref{subsec:cs-ro} is to apply the protection where the components are
genuinely coupled, namely the aggregate shortfall cost, which restores the
budget's meaning.
 
\subsection{Static versus adjustable robust optimization}
\label{subsec:ro-adjustable}
 
The formulation above is static: every variable is fixed before $\bm{\xi}$ is
observed. For a first-stage decision this is correct. For an operational
decision it is wrong, and it is the main reason robust models acquire a
reputation for excessive conservatism. A static UAM model must choose a flight
schedule that works under the worst demand vector in $\mathcal{U}$, whereas a
real dispatcher sees the demand and then chooses.
 
Adjustable robust optimization repairs this by letting wait-and-see variables
depend on the realization, $\mathbf{w} = \mathbf{w}(\bm{\xi})$. The adjustable
counterpart is much less conservative than the static one, but optimizing over
arbitrary functions of $\bm{\xi}$ is generally NP-hard
\citep{ben2004adjustable}. The standard remedy restricts the dependence to
be affine,
 
\begin{equation}
\mathbf{w}(\bm{\xi}) \;=\; \mathbf{w}^{0} + \mathbf{W}\bm{\xi},
\label{eq:affine-rule}
\end{equation}
 
with $\mathbf{w}^{0}$ and $\mathbf{W}$ chosen now and the realization
substituted later. The affinely adjustable counterpart recovers tractability,
reducing in important cases to a linear or semidefinite program
\citep{ben2004adjustable}. In UAM terms, \eqref{eq:affine-rule} encodes a
dispatch rule rather than a dispatch: add a fixed fraction of a flight for each
extra unit of realized demand, rather than committing to a fixed number of
flights.
 
The difference plays a role in the understanding of the results reported in Section \ref{sec:case-study}. Indeed, the robust model analyzed in this section is a static one where the schedule is set before observing the demand, and it is characterized by the maximum expected cost out of the four models analyzed. This cost difference can be attributed to both the real cost for this level of reliability and the static constraint imposed by the model. The static version is retained because its counterpart is transparent enough to write out in full, which suits the purpose of the case study; a deployed model would have good reason to adjust.

\section{Distributionally Robust Optimization for UAM Systems}
\label{sec:dro}
 
Sections~\ref{sec:sp} and~\ref{sec:ro} occupy opposite ends of an
informational scale. Stochastic programming assumes the distribution is known;
robust optimization assumes nothing beyond a range. Neither describes the
situation a UAM planner is usually in, which is holding a modest sample of
observations and knowing that the distribution estimated from it is not the
distribution that will govern operations.
 
Distributionally robust optimization occupies that middle ground. It replaces
the single distribution $\mathbb{P}$ by a family $\mathcal{B}$ of candidate
distributions, called an ambiguity set, and protects against the worst member
of the family,
 
\begin{equation}
\min_{\mathbf{h} \,\in\, \mathcal{H}} \;\;
C(\mathbf{h}) \;+\;
\sup_{\mathbb{P} \,\in\, \mathcal{B}}
\; \mathbb{E}_{\mathbb{P}}\bigl[\, Q(\mathbf{h}, \bm{\xi}) \,\bigr].
\label{eq:dro-general}
\end{equation}
 
The set $\mathcal{B}$ carries the modeling weight that $\mathbb{P}$ carried in
Section~\ref{sec:sp} and $\mathcal{U}$ carried in Section~\ref{sec:ro}, and
the two limiting cases are instructive. A singleton $\mathcal{B}$ recovers
stochastic programming. An ambiguity set containing every distribution
supported on $\mathcal{U}$ recovers robust optimization, since the worst
member concentrates all mass on the worst point. Everything of interest lies
between.
 
\subsection{Ambiguity sets}
\label{subsec:dro-sets}
 
Three constructions dominate, and they differ in what they take as given.
 
Moment-based sets fix summary statistics rather than the distribution itself.
A representative version constrains the mean and covariance to lie within
confidence regions estimated from data,
 
\begin{equation}
\mathcal{B}^{\text{mom}} =
\Bigl\{\, \mathbb{P} \;:\;
\bigl(\mathbb{E}_{\mathbb{P}}[\bm{\xi}] - \hat{\bm{\mu}}\bigr)^{\top}
\hat{\bm{\Sigma}}^{-1}
\bigl(\mathbb{E}_{\mathbb{P}}[\bm{\xi}] - \hat{\bm{\mu}}\bigr) \le \gamma_{1},
\;\;
\mathbb{E}_{\mathbb{P}}\bigl[(\bm{\xi}-\hat{\bm{\mu}})(\bm{\xi}-\hat{\bm{\mu}})^{\top}\bigr]
\preceq \gamma_{2}\hat{\bm{\Sigma}} \,\Bigr\}.
\label{eq:amb-moment}
\end{equation}
 
This suits UAM parameters for which an operator can defend a mean and a spread
but not a shape, and the resulting problems are often tractable as semidefinite programs \citep{delage2010distributionally}. This constraint arises since it is possible for two distributions with similar first two moments to display significantly different tail properties, and tail properties are what really matter when dealing with safety-critical planning. This idea has been generalized by considering more general ambiguity sets with convex support and moment constraints \citep{wiesemann2014distributionally}.
 
Divergence-based sets collect distributions close to an empirical estimate in
a statistical divergence such as Kullback--Leibler. Their weakness in the UAM
setting is structural: divergences of this type are finite only when the
candidate distribution is absolutely continuous with respect to the reference.
A distribution that places mass on a demand level never yet observed is
excluded by construction, which is precisely the case a planner most wants
protection against.
 
Wasserstein sets avoid that problem by measuring distance through transport
rather than likelihood ratios. Writing $\hat{\mathbb{P}}_{N}$ for the
empirical distribution of $N$ observations, the type-1 Wasserstein ball is
 
\begin{equation}
\mathcal{B}_{\varepsilon}(\hat{\mathbb{P}}_{N}) =
\bigl\{\, \mathbb{P} \;:\;
W_{1}\bigl(\mathbb{P}, \hat{\mathbb{P}}_{N}\bigr) \le \varepsilon \,\bigr\},
\qquad
W_{1}(\mathbb{P}, \mathbb{Q}) =
\inf_{\pi \in \Pi(\mathbb{P},\mathbb{Q})}
\int \lVert \bm{\xi} - \bm{\xi}' \rVert \, \mathrm{d}\pi ,
\label{eq:wasserstein-ball}
\end{equation}
 
where $\Pi$ is the set of couplings with the given marginals. The ball
contains distributions supported anywhere, provided the mass is not moved too
far, which makes it the natural choice when the sample is small and
unrepresentative \citep{mohajerin2018data}.
 
\subsection{Wasserstein ambiguity for data-driven UAM planning}
\label{subsec:dro-wasserstein}
 
Three properties make \eqref{eq:wasserstein-ball} well matched to UAM.
 
It degrades gracefully with sample size. The radius $\varepsilon$ can be
chosen so that the true distribution lies inside the ball with a specified
confidence, which yields a bound on out-of-sample performance that holds with
that same confidence \citep{mohajerin2018data}. For a service with a few weeks
of operating data, this is a stronger statement than anything the stochastic
model of Section~\ref{sec:sp} can offer.
 
The problem still has a tractable solution. Under reasonable assumptions, the inner supremum allows for a reformulation as a finite convex program, which means that the obtained problem belongs to the same problem class as the deterministic formulation rather than representing a fundamentally harder object \citep{mohajerin2018data}. Section~\ref{subsec:cs-dro} considers a restricted version of this construction in the UAM case, with the ambiguity being limited to the observed support, and the problem being reduced to a linear program with $N$ second-stage blocks and $N^2$ ambiguity constraints. This construction comes with the trade-off of losing the guarantee described above.

The parameter behaves in an expected way. Setting $\varepsilon = 0$ perfectly recovers the sample average approximation, so that the stochastic model is the limit rather than a competing alternative. Increasing $\varepsilon$ moves probability mass to expensive realizations, and when it becomes larger than a particular radius, it concentrates it on the most expensive realization. The case study demonstrates both cases: with $\varepsilon = 0$, the stochastic solution with thirteen aircraft is recovered, and the model becomes saturated at sixteen once $\varepsilon$ is large enough to make it concentrate its mass on the most expensive observed realization.

Comparison with the framework discussed in Section~\ref{sec:ro} is the practically interesting one, and the result of the comparison is not clear from the start. Both models increase reliability via increasing capacity, but they rely on different information to choose how to do that. Budgeted robust optimization protects an interval around the nominal value and treats any point of this interval as equally feasible. On the other hand, the Wasserstein ambiguity is grounded on the observed data, and the protection provided by it goes to the vicinity of the realized points. For the UAM problem, the latter approach converts cost into reliability much more effectively: adding one aircraft and increasing expected cost by $1.2\%$ lowers the failure rate by a factor of eight, while the robust strategy requires a $7.9\%$ increase to remove observed failures entirely. The two models are clearly not the same because the robust strategy provides the reliability level that cannot be reached with the distributionally robust one; however, whenever the data are available, protection can be provided more effectively in terms of cost.
 
\subsection{Risk measures and calibrating conservatism}
\label{subsec:dro-risk}
 
Expectations, worst cases over sets, and worst cases over distributions all
summarize a cost distribution by a single number, and none of them describes
its tail. Risk measures do this directly. For a loss $Z$ and level $\beta$,
the value at risk is the $\beta$-quantile, and the conditional value at risk is
the mean of the losses beyond it,
 
\begin{equation}
\mathrm{CVaR}_{\beta}(Z) \;=\;
\min_{\tau \in \mathbb{R}} \;\;
\Bigl\{\, \tau + \tfrac{1}{1-\beta}\,
\mathbb{E}\bigl[\,(Z - \tau)^{+}\,\bigr] \,\Bigr\}.
\label{eq:cvar}
\end{equation}
 
It is the representation in equation~\eqref{eq:cvar} which makes CVaR suitable for optimization – convexity in the decision variable allows joint minimization with $\tau$, and thus, mean-CVaR problems remain in the same class \citep{rockafellar2000optimization}. In contrast, Value at Risk does not have this feature, which is why CVaR is used despite being less intuitive than VaR for financiers.
 
There are two reasons to prefer CVaR for UAM. First, CVaR is coherent, and therefore the total operation will not be attributed greater risk than its constituent parts, which is important if vertiports and fleets were to be designed independently and then combined together. Second, CVaR considers the size of shortfall rather than only its probability, which makes sense in the context of the service where failure to accommodate two people and forty is a different thing. Section~\ref{sec:case-study} reports CVaR at the $95\%$ level
for all four models, and it separates them in a way that expected cost does
not.
 
Calibration remains an unresolved practical issue. Parameters $\Gamma$ and $\varepsilon$ play the role of conservatism knobs but cannot be interchanged and do not have any obvious defaults. The defensible procedure is empirical: hold out part of the data, solve for a range of parameter values, and select the smallest value meeting the required reliability. This is what Sections~\ref{subsec:cs-results} and~\ref{subsec:cs-feasibility} do, converting an abstract parameter into something a planner can act on, cost of certain level of safety. Radius derived from theoretical considerations (so that probability mass of the corresponding ball covers the true distribution with high probability \citep{mohajerin2018data}) is usually more conservative than the one derived through cross-validation procedure.

\section{Reliability, Safety, and Service-Level Metrics}
\label{sec:reliability}
 
Sections~\ref{sec:sp} to~\ref{sec:dro} produce different plans from the same
data. Choosing between them requires measures that expose where they differ,
and cost alone does not. A plan that is cheaper on average may fail a service
target most of the time, as Section~\ref{sec:case-study} demonstrates. This
section defines the quantities used to make that visible.
 
A prior distinction governs all of them. A metric computed on the data used to
build a plan describes the fit; a metric computed on data withheld from that
process describes the plan. The two can differ substantially, and only the
second answers the question a planner is asking. Every measure below is
therefore defined for a fixed first-stage decision $\mathbf{h}$ evaluated over
realizations drawn independently of those used in optimization.
 
\subsection{Service level and shortfall}
\label{subsec:rel-service}
 
The natural primary measure for a passenger service is the share of demand
carried. For a realization $\bm{\xi}$ with total demand $D(\bm{\xi})$ and
unserved demand $U(\mathbf{h}, \bm{\xi})$, the realized service level is
 
\begin{equation}
S(\mathbf{h}, \bm{\xi}) \;=\; 1 - \frac{U(\mathbf{h}, \bm{\xi})}{D(\bm{\xi})} .
\label{eq:service-level}
\end{equation}
 
Two summaries of~\eqref{eq:service-level} are needed, and reporting only one
is a common error. The mean service level
$\mathbb{E}[S(\mathbf{h}, \tilde{\bm{\xi}})]$ describes typical performance.
The probability of missing a target $\beta$,
 
\begin{equation}
\Pr\bigl\{\, S(\mathbf{h}, \tilde{\bm{\xi}}) < \beta \,\bigr\},
\label{eq:violation-prob}
\end{equation}
 
describes how often the service is unacceptable. These need not move together.
In Section~\ref{subsec:cs-results} the stochastic and distributionally robust
plans differ by under two percentage points in mean service level, $0.970$
against $0.988$, while their violation probabilities differ roughly eightfold,
$0.180$ against $0.023$, because the plan with the higher average fails by
small margins far more frequently.
 
Expected shortfall in passengers, $\mathbb{E}[U(\mathbf{h}, \tilde{\bm{\xi}})]$,
complements both by weighting failures according to size. A ratio such
as~\eqref{eq:service-level} treats a shortfall of two passengers on a small
route as equivalent to a proportionally similar shortfall on a large one; the
absolute measure does not.
 
An important caveat applies to any model in which shortfall is penalized
rather than forbidden. Such a model always admits a feasible second stage,
because unserved demand absorbs whatever capacity cannot carry. Reported
violation rates then measure service failure, not infeasibility. Feasibility problems can arise only when reliability is constrained, which is explained in Section~\ref{subsec:cs-ccp}. In this case, the constraint could turn out to be too strict and leave no feasible solution. It needs to be specified every time the number of violations is reported.
 
\subsection{Cost dispersion and tail risk}
\label{subsec:rel-tail}
 
The metrics of reliability assess the quality of service, while an analogous group of metrics assesses cost-related issues. The standard deviation of the actual cost is the simplest, but often the most discriminating, metric, because risk mitigation typically begins by reducing variance rather than by lowering the mean. In Section~\ref{subsec:cs-results}, the robust policy has the largest expected cost among all four policies and achieves approximately one-third of the cost standard deviation of the second most protected plan, and one-fifth of that of the least protected.

Tail-based metrics are more informative than dispersion metrics if what is at issue is a poor result rather than uncertainty. The conditional value at risk metric, as defined in~\eqref{eq:cvar}, is the natural choice, and its computation using out-of-sample realizations needs no modification: it is simply the mean cost of the worst $(1-\beta)$ portion of the observations. The reporting of the largest observed cost along with CVaR is a simple bound that may be informative, but is sample-size dependent in a different way.
 
Where an operator's concern is financial rather than operational, the same
apparatus applies to profit. A value-at-risk constraint on the profit of a
vertiport network converts the question from expected return to the
probability of loss, and the two can rank plans differently
\citep{gottschalg2026vertiport}. Which measure governs is a decision for the
operator, not the modeler, and a chapter-level recommendation would be
misplaced. What can be recommended is that the choice be made explicitly, since
a plan optimal under one criterion is routinely mediocre under another.
 
\subsection{Safety margins and resilience}
\label{subsec:rel-safety}
 
Service and cost measures treat all failures as commensurable. Safety
requirements do not, and they enter a UAM model differently: as hard
constraints rather than penalized terms, because no penalty coefficient
correctly prices an aircraft with insufficient charge to reach a landing site.
 
Energy reserve is the clearest example. Battery capacity for eVTOL designs is
commonly sized for maximum range plus a fixed reserve rather than for the
nominal mission \citep{sripad2021promise}, and the corresponding model
constraint bounds state of charge below by a reserve level that no realization
may breach. Because published performance figures generally exclude
degradation, and are therefore closer to an end-of-life minimum than a
lifetime average \citep{sripad2021promise}, a reserve calibrated to nominal
specifications understates what an ageing fleet requires.
 
The last two metrics have importance for networks with few nodes. The first is the concept of landing reachability: whether every plane at every point during its mission has enough energy to get to a landing site even under unfavorable circumstances. The second is recovery time: how long it will take the network to resume its operations after an interruption. Both metrics are operationally significant in situations when either some of the vertiports are shut down or weather affects the capacity for a certain period, rather than permanently.

Weather highlights the need to consider these metrics separately from metrics of general service quality. In fact, the wind conditions at candidate vertiport sites cause cancellations to occur in specific seasons and at specific times of the day \citep{schweiger2023impact} so that the same plan may look acceptable on an annual basis but fail systematically during those periods of time when it is supposed to work. Therefore, reliability metrics should be presented conditionally as well.

\section{Computational Strategies}
\label{sec:computation}
 
In contrast, the sizes of the formulations discussed in Sections~\ref{sec:sp} to~\ref{sec:dro} scale quite differently. A scenario-based stochastic program keeps one copy of the second stage for each scenario, thus its size scales with the accuracy of the uncertainty modeling. In turn, a robust counterpart has a predetermined number of dual variables per each uncertain parameter, so its size is essentially independent from the fidelity of uncertainty modeling \citep{bertsimas2004price}. A distributionally robust formulation with an empirical support is somewhere in-between; it consists of $N$ second stage blocks and $N^{2}$ ambiguity constraints. Therefore, solvability is determined more by these scaling properties than any intrinsic computational difficulty of the problems.

The baseline is already very poor even without uncertainties. A deterministic multi-eVTOL routing problem with battery, vertiport, and corridor capacity constraints requires solver time measured in hours for configurations with twenty passenger groups and four aircraft, and exhausts memory an order of magnitude below realistic network sizes \citep{han2026rolling}. Every attempt at uncertainty modeling will inherit that baseline complexity.
 
\subsection{Sample sizing and scenario reduction}
\label{subsec:comp-sampling}
 
For sampled models the first computational question is how many scenarios are
needed. The answer is empirical and should be established before the model is
used for decisions: solve at increasing sample sizes and observe when the
objective and the selected solution stabilize. In a UAM vertiport siting study
using Monte Carlo sampling of traveler mode choices, the objective value
stabilizes at roughly six hundred draws, and at one thousand the algorithm
returns an identical solution across ten independent runs
\citep{guo2025planning}. Reporting such a curve is inexpensive and it
forestalls the objection that a result is an artifact of the sample.
 
Scenario reduction attacks the same problem from the other direction, by
replacing a large scenario set with a smaller one chosen to preserve the
distribution's relevant structure. It is worth attempting when scenarios are
cheap to generate but expensive to carry, which is the usual situation when
demand is simulated from a behavioral model.
 
A third approach avoids evaluating every candidate at full precision.
Simulation-based learning treats first-stage candidates as competing
alternatives and allocates computational effort adaptively, discarding weak
candidates after few evaluations and reserving repeated sampling for
promising ones. Applied to a risk-averse vertiport and fleet siting problem,
this keeps a problem with hundreds of candidate locations tractable, though
still at a cost of tens of hours \citep{gottschalg2026vertiport}. The same
study illustrates a complementary economy: approximating the second-stage
mixed-integer program with a fast heuristic, verified against exact solutions
on a large set of small instances, where the heuristic gap is around two and a
half percent.
 
\subsection{Decomposition and cutting planes}
\label{subsec:comp-decomposition}
 
Exact algorithms depend on natural structures and not on reducing size. The extensive form \eqref{eq:sp-extensive} has a characteristic shape: first-stage variables couple otherwise independent scenario blocks. Benders decomposition, known in this setting as the L-shaped method, exploits it by solving a master problem in $\mathbf{h}$ alone and generating cuts from the scenario subproblems, which are solved separately and in parallel \citep{birge1997introduction}. The approach scales with scenario count far better than solving the extensive form directly, and it is the default for two-stage models large enough to resist a monolithic solve.

Decomposition is what makes large scenario sets affordable in practice. In air traffic capacity planning, exploiting the problem's structure is what allows a model to work with a large number of traffic scenarios at all, and the pool of solutions it produces can then be used to construct decision policies rather than a single plan \citep{starita2020air}.
 
Lagrangian relaxation applies where the coupling runs the other way, through
constraints that link otherwise separable components, such as shared vertiport
capacity across an operating period. Dualizing those constraints separates the
problem and yields bounds, at the cost of a duality gap that must be closed by
other means. 
 
Alternating direction methods offer a middle path, splitting a model into
subproblems that are individually easy and coordinating them through
multipliers. An eVTOL scheduling model integrating flight assignment, routing,
charging, and takeoff-landing decisions has been decomposed this way, with the
resulting subproblems solved by forward dynamic programming over a
space-time-state network \citep{guo2026optimising}.
 
Cutting-plane methods are the natural counterpart for robust and
distributionally robust models. Rather than writing out the full counterpart in
advance, they solve a relaxation, identify the worst realization or
distribution for the current solution, add the corresponding constraint, and
repeat. This is attractive when the counterpart is large but few of its
constraints are ever active, and it is the practical route when the ambiguity
set admits a tractable separation problem but an unwieldy explicit
reformulation \citep{mohajerin2018data}.
 
\subsection{Heuristics, matheuristics, and real-time solution}
\label{subsec:comp-heuristics}
 
Exact methods run out at realistic UAM network sizes, and the literature has
converged on tailored heuristics rather than general-purpose ones. The
distinction matters. A generic metaheuristic applied to a UAM scheduling model
performs markedly worse than one whose solution representation reflects the
problem's structure: a genetic algorithm encoding routing and turnaround
decisions in separate layers matches the exact optimum in thirteen of fifteen
instances a solver could close, where a standard particle swarm
implementation matches only four, and it dominates on the larger instances the
solver cannot close at all \citep{han2026rolling}.
 
The same lesson appears in siting. A myopic greedy rule that never revisits
earlier selections recovers only a fraction of the cost savings achieved by a
variant that re-evaluates the whole network at each step, while the improved
variant reaches solution quality comparable to simulated annealing at roughly
five percent of its runtime \citep{guo2025planning}. Here speed is crucial not only due to the practical aspects discussed above but also for the ability to run a variety of network scenarios rather than a single one for a proper sensitivity analysis.

Matheuristics combine both families by means of applying exact optimization to a certain subproblem within the heuristic search procedure. One may solve a part of the first-stage decisions and find an optimal solution for the remaining part of the problem, or solve a heuristic solution and then repair it using a constrained mixed-integer programming model.

In the context of real-time decision-making, there is another restriction on time: not the overall time required for computations but the time needed for processing each instance. A rolling horizon approach will require the resolution of each instance prior to the beginning of the next epoch. This way the model size will be restricted irrespectively of the amount of computation power available. The use of the previous solution as a warm start is the main source of efficiency in such an approach and it is effective because consecutive instances differ only in recent observations. Learning-assisted approaches extend this idea by using past solutions to predict good starting points or to fix variables that have been stable across recent solves, though evidence in the UAM setting remains preliminary.

\section{Illustrative Case Study: Multi-Vertiport Fleet Planning under Uncertainty}
\label{sec:case-study}
 
The aforementioned models are applied to one specific problem instance. Using only one instance allows for direct comparison since the sets, parameters, and constraints stay the same in all cases, while only the way of dealing with uncertainty differs. It is also important to stress that the chosen instance is quite small and therefore allows for solving the model exactly with open-source software.
 
\subsection{Problem setting}
\label{subsec:cs-setting}
 
An operator serves a metropolitan area with four vertiports, two in the city
center and two in outlying districts, over a two-hour morning peak divided
into four slots of thirty minutes. Eight directional origin--destination pairs
carry passenger demand, which is heavily imbalanced: inbound flows from the
outlying vertiports account for roughly seventy percent of total demand and
peak in the middle two slots. The fleet is homogeneous, with four seats per
aircraft.
 
Two decisions are committed before the peak begins. The operator chooses how
many aircraft to base at each vertiport and how many chargers to install
there. Once demand is observed, flights are operated, aircraft are recharged,
empty repositioning flights may be flown to correct the directional imbalance,
and any demand that cannot be served is lost at a penalty. The first pair of
decisions is here-and-now; the rest are wait-and-see, in the sense of
Section~\ref{sec:decision-structure}.
 
Table~\ref{tab:cs-notation} collects the notation and
Table~\ref{tab:cs-assumptions} the modeling assumptions.
 
\begin{table}[htbp]
\centering
\caption{Notation for the case study}
\label{tab:cs-notation}
\begin{tabular}{ll}
\hline\noalign{\smallskip}
Symbol & Meaning \\
\noalign{\smallskip}\hline\noalign{\smallskip}
$\mathcal{I}$ & set of vertiports, $|\mathcal{I}|=4$ \\
$\mathcal{T}$ & set of time slots, $\mathcal{T}=\{1,\dots,4\}$ \\
$\mathcal{A}$ & set of origin--destination pairs, $|\mathcal{A}|=8$ \\
$\mathcal{R}$ & set of ordered vertiport pairs available for repositioning \\
$\kappa$ & seats per aircraft \\
$c^{a}, c^{z}$ & cost of basing one aircraft, of installing one charger \\
$c^{f}, c^{r}$ & operating cost of a revenue flight, of a repositioning flight \\
$p$ & penalty per unserved passenger \\
$y^{\max}, z^{\max}$ & fleet size limit, charger limit per vertiport \\
$\tilde{d}_{ijt}$ & uncertain demand on pair $(i,j)$ in slot $t$ \\
$\bar{d}_{ijt}, \hat{d}_{ijt}$ & nominal demand and its deviation \\
\noalign{\smallskip}\hline\noalign{\smallskip}
$y_i, z_i$ & aircraft based at $i$, chargers installed at $i$ \\
$x_{ijt}$ & revenue flights on $(i,j)$ in slot $t$ \\
$e_{ijt}$ & empty repositioning flights on $(i,j)$ in slot $t$ \\
$u_{ijt}$ & unserved passengers on $(i,j)$ in slot $t$ \\
$a_{it}, b_{it}$ & charged and depleted aircraft at $i$ at the start of slot $t$ \\
$r_{it}$ & aircraft recharged at $i$ during slot $t$ \\
\noalign{\smallskip}\hline
\end{tabular}
\end{table}
 
\begin{table}[htbp]
\centering
\caption{Modeling assumptions of the case study instance}
\label{tab:cs-assumptions}
\small
\begin{tabular}{p{4.2cm}p{7.6cm}}
\hline\noalign{\smallskip}
Element & Assumption \\
\noalign{\smallskip}\hline\noalign{\smallskip}
Slot duration & 30 minutes; four slots covering a two-hour peak \\
Flight duration & One flight occupies one slot, origin to destination \\
Charging & An aircraft arriving in slot $t$ may be recharged during
  slot $t$ if a charger is free, and is available again in slot $t+1$ \\
Battery & Represented by the charge--discharge cycle only; no
  state-of-charge or degradation model \\
Repositioning & Empty flights permitted between any ordered pair of
  vertiports at a lower unit cost \\
Unserved demand & Lost in the slot in which it arises; no carryover
  to later slots \\
Demand & Independent lognormal on each pair and slot, coefficient of
  variation $0.35$; no spatial or temporal correlation \\
Decision variables & $y_i$, $z_i$, $x_{ijt}$, $e_{ijt}$ integer;
  $u_{ijt}$, $a_{it}$, $b_{it}$, $r_{it}$ continuous \\
Costs & Normalized cost units for a single peak period, not
  currency; capital terms are period-equivalent \\
\noalign{\smallskip}\hline
\end{tabular}
\end{table}
 
Parameter values are $\kappa=4$, $c^{a}=900$, $c^{z}=350$, $c^{f}=55$,
$c^{r}=40$, $p=900$, $y^{\max}=20$, and $z^{\max}=6$. These are normalized
cost units rather than currency, chosen so that the instance sits in an
operationally meaningful regime in which the deterministic plan serves
approximately ninety-eight percent of nominal demand and the fleet limit is
not binding; Section~\ref{subsec:cs-sensitivity} reports how the results move
with the penalty. Total nominal demand over the peak is $94.8$ passengers.
Demand on each pair and slot is drawn independently from a lognormal
distribution with the stated mean and a coefficient of variation of $0.35$,
which keeps realizations nonnegative and right-skewed. Independence across
pairs and slots is an illustrative simplification; correlated demand would
strengthen the case for the budgeted uncertainty set of
Section~\ref{subsec:cs-ro}, since simultaneous deviations would then be more
likely than the independent model implies. The robust and distributionally
robust models do not use this distribution; it is the data-generating process,
treated as unknown by every model except the stochastic program, which
observes a finite sample from it.
 
\subsection{Deterministic benchmark}
\label{subsec:cs-deterministic}
 
Replacing $\tilde{d}_{ijt}$ by its mean $\bar{d}_{ijt}$ gives the benchmark
model. Total departures from and arrivals at vertiport $i$ in slot $t$,
counting both revenue and repositioning flights, are abbreviated as
\begin{equation}
\mathrm{dep}_{it} = \!\!\sum_{j:(i,j)\in\mathcal{A}}\!\! x_{ijt}
                  + \!\!\sum_{j:(i,j)\in\mathcal{R}}\!\! e_{ijt},
\qquad
\mathrm{arr}_{it} = \!\!\sum_{j:(j,i)\in\mathcal{A}}\!\! x_{jit}
                  + \!\!\sum_{j:(j,i)\in\mathcal{R}}\!\! e_{jit}.
\label{eq:depar}
\end{equation}
The model is
 
\begin{align}
\min \quad & c^{a}\!\sum_{i\in\mathcal{I}} y_i
        + c^{z}\!\sum_{i\in\mathcal{I}} z_i
        + c^{f}\!\!\sum_{(i,j)\in\mathcal{A}}\sum_{t\in\mathcal{T}}\! x_{ijt}
        + c^{r}\!\!\sum_{(i,j)\in\mathcal{R}}\sum_{t\in\mathcal{T}}\! e_{ijt}
        + p\!\!\sum_{(i,j)\in\mathcal{A}}\sum_{t\in\mathcal{T}}\! u_{ijt}
        \label{eq:det-obj}\\
\text{s.t.}\quad
& \kappa\, x_{ijt} + u_{ijt} \;\ge\; \bar{d}_{ijt},
  && \forall (i,j)\in\mathcal{A},\; t\in\mathcal{T} \label{eq:serve}\\
& \mathrm{dep}_{it} \;\le\; a_{it},
  && \forall i\in\mathcal{I},\; t\in\mathcal{T} \label{eq:avail}\\
& a_{i,t+1} \;=\; a_{it} - \mathrm{dep}_{it} + r_{it},
  && \forall i\in\mathcal{I},\; t\in\mathcal{T} \label{eq:flow-a}\\
& b_{i,t+1} \;=\; b_{it} + \mathrm{arr}_{it} - r_{it},
  && \forall i\in\mathcal{I},\; t\in\mathcal{T} \label{eq:flow-b}\\
& r_{it} \;\le\; b_{it} + \mathrm{arr}_{it},
  \qquad r_{it} \;\le\; z_i,
  && \forall i\in\mathcal{I},\; t\in\mathcal{T} \label{eq:charge}\\
& a_{i1} = y_i, \quad b_{i1} = 0,
  && \forall i\in\mathcal{I} \label{eq:init}\\
& \textstyle\sum_{i} y_i \le y^{\max}, \quad z_i \le z^{\max} \label{eq:caps}\\
& y_i, z_i, x_{ijt}, e_{ijt} \in \mathbb{Z}_{+},
  \quad u, a, b, r \;\ge\; 0. \label{eq:nonneg}
\end{align}
 
Constraint~\eqref{eq:serve} either flies a passenger or records the demand as
lost. Constraints~\eqref{eq:flow-a}--\eqref{eq:charge} track the aircraft
cycle: an aircraft that flies in slot $t$ arrives depleted, may be recharged in
the same slot if a charger is free, and becomes available again in slot $t+1$.
Flights and repositioning movements are integer, since an aircraft either
flies a leg or does not. This matters more than it may appear. Relaxing
$x_{ijt}$ and $e_{ijt}$ to continuous values permits fractional flights, so
that five passengers can be carried by $1.25$ four-seat aircraft; on this
instance the relaxation understates realized cost by roughly sixteen percent
and overstates the service level by nine percentage points when the same
first-stage decision is evaluated both ways. The integer formulation solves in
under a second, so the relaxation offers no compensating advantage here.
 
It is convenient to write $Q(y,z,d)$ for the optimal value of the second-stage
problem \eqref{eq:serve}--\eqref{eq:nonneg} given a first-stage decision
$(y,z)$ and a demand vector $d$, and $C(y,z)$ for the capital cost. Every
model below differs only in how $Q$ is aggregated over uncertainty.
 
\subsection{Two-stage stochastic program}
\label{subsec:cs-sp}
 
Given $N$ demand samples $d^{1},\dots,d^{N}$ drawn from the empirical
distribution $\hat{\mathbb{P}}$, the sample average approximation minimizes
expected total cost,
 
\begin{equation}
\min_{y,z} \;\; C(y,z) \;+\; \frac{1}{N}\sum_{k=1}^{N} Q(y,z,d^{k}).
\label{eq:sp}
\end{equation}
 
A separate copy of the second-stage variables is created for each sample, so
the problem size grows linearly in $N$. Here $N=30$.
 
\subsection{Robust counterpart with a budgeted uncertainty set}
\label{subsec:cs-ro}
 
The robust model discards the distribution and protects against the worst
demand vector in the set
 
\begin{equation}
\mathcal{U}_{\Gamma} \;=\;
\Bigl\{\, d_{ijt} = \bar{d}_{ijt} + \xi_{ijt}\hat{d}_{ijt} \;:\;
\xi \in [0,1]^{|\mathcal{A}|\cdot|\mathcal{T}|},\;
\textstyle\sum_{ijt} \xi_{ijt} \le \Gamma \,\Bigr\},
\label{eq:budget-set}
\end{equation}
 
with $\hat{d}_{ijt}$ set to one standard deviation of the generating
distribution. The set~\eqref{eq:budget-set} is the budgeted uncertainty set of
\citet{bertsimas2004price}. The budget $\Gamma$ limits how many components may
deviate simultaneously, so $\Gamma=0$ recovers the deterministic model and
$\Gamma=|\mathcal{A}|\cdot|\mathcal{T}|$ gives full box protection.
 
Because each service constraint~\eqref{eq:serve} involves only its own
component of $\xi$, imposing robustness constraint by constraint would make
the budget inactive and collapse $\mathcal{U}_{\Gamma}$ to a box. The budget
becomes meaningful when protection is applied to the aggregate spill cost,
where the components are coupled through the sum. Let $u^{0}_{ijt}$ denote
spill at nominal demand and $u^{1}_{ijt}$ spill when component $(i,j,t)$
deviates in full, so that $u^{1}_{ijt}-u^{0}_{ijt}$ is the marginal loss caused
by that deviation. The adversary selects at most $\Gamma$ of these marginal
losses, and linear programming duality replaces that selection by
 
\begin{equation}
\min_{\lambda,\mu \ge 0} \;\; \Gamma\lambda + \sum_{(i,j)\in\mathcal{A}}\sum_{t\in\mathcal{T}} \mu_{ijt}
\qquad \text{s.t.} \qquad
\lambda + \mu_{ijt} \;\ge\; u^{1}_{ijt} - u^{0}_{ijt}.
\label{eq:ro-dual}
\end{equation}
 
The robust model minimizes $C(y,z)$ plus the nominal second-stage cost, which
includes the spill penalty at nominal demand, plus the protection term
$p\,(\Gamma\lambda + \sum_{ijt} \mu_{ijt})$, subject to
\eqref{eq:avail}--\eqref{eq:nonneg}, \eqref{eq:ro-dual}, and the pair of
service constraints defining $u^{0}$ and $u^{1}$.
 
This formulation is static: flights are fixed before demand is observed,
whereas the stochastic and distributionally robust models above choose flights
after each realization. The robust plan is therefore constrained in two ways
at once, by the uncertainty set and by non-adaptability, and its cost relative
to the others should be read accordingly. Section~\ref{sec:ro} discusses the
adjustable alternative, which would place the robust model lower on the
cost--reliability frontier reported below.
 
\subsection{Distributionally robust model}
\label{subsec:cs-dro}
 
The distributionally robust model replaces the single empirical distribution by
a family of distributions close to it. Ambiguity is taken over distributions
supported on the observed samples, within a type-1 Wasserstein ball of radius
$\varepsilon$ under the $\ell_1$ ground metric
$\rho_{jk} = \lVert d^{j} - d^{k}\rVert_{1}$ \citep{mohajerin2018data}:
 
\begin{equation}
\min_{y,z} \;\; C(y,z) \;+\;
\sup_{\mathbb{P} \in \mathcal{B}_{\varepsilon}(\hat{\mathbb{P}})}
\mathbb{E}_{\mathbb{P}}\bigl[ Q(y,z,\tilde{d}) \bigr].
\label{eq:dro}
\end{equation}
 
The inner supremum is a linear program in the transport plan, and strong
duality converts it into a minimization that merges with the outer problem:
 
\begin{equation}
\sup_{\mathbb{P} \in \mathcal{B}_{\varepsilon}(\hat{\mathbb{P}})}
\mathbb{E}_{\mathbb{P}}[Q]
\;=\;
\min_{\lambda \ge 0,\; \alpha} \;\;
\lambda\varepsilon + \frac{1}{N}\sum_{j=1}^{N}\alpha_j
\qquad \text{s.t.} \qquad
\alpha_j \;\ge\; Q(y,z,d^{k}) - \lambda \rho_{jk}
\;\;\; \forall j,k.
\label{eq:dro-dual}
\end{equation}
 
The result is a single mixed-integer program with $N$ second-stage blocks and
$N^2$ ambiguity constraints. At $\varepsilon=0$ the radius term vanishes and
any sufficiently large finite $\lambda$ makes the ambiguity constraints
non-binding except at $j=k$, where $\rho_{jj}=0$, so the model
recovers~\eqref{eq:sp}: the stochastic program is the limiting case of the
distributionally robust one. As $\varepsilon$ grows, the worst-case
distribution shifts mass toward costly observed samples, and beyond some radius
it concentrates on the most costly of them, after which further increases
change nothing.
 
Two consequences of restricting the support deserve statement. Confining
ambiguity to the observed atoms reduces the inner problem from a supremum over
a continuum to a maximization over $N$ points, which is what keeps the
reformulation tractable and small enough to write out in full. It is, however,
a restriction of the general Wasserstein ball, so the worst-case expectation
obtained here is a lower bound on the unrestricted one, and the model protects
less than a full Wasserstein formulation at the same radius. The finite-sample
performance guarantees available for the unrestricted problem therefore do not
transfer directly to this formulation, and $\varepsilon$ is treated below as a
conservatism parameter calibrated on held-out data rather than as a confidence
radius. The saturation observed at large $\varepsilon$ is a symptom of the same
restriction: mass cannot move to demand levels that were never sampled.
 
\subsection{Reliability as a constraint}
\label{subsec:cs-ccp}
 
In all four models above, shortfall is penalized rather than forbidden, so the
second stage is always feasible. Reliability can instead be imposed directly.
Requiring that at least a share $\beta$ of demand be served, and allowing at
most a fraction $\eta$ of samples to violate that requirement, gives the
chance-constrained model
 
\begin{equation}
\sum_{(i,j)\in\mathcal{A}}\sum_{t\in\mathcal{T}} u^{k}_{ijt}
\;\le\; (1-\beta)\, D^{k} + \beta D^{k} v_k,
\qquad
\sum_{k=1}^{N} v_k \;\le\; \eta N,
\qquad v_k \in \{0,1\},
\label{eq:ccp}
\end{equation}
 
where $D^{k}$ is total demand in sample $k$ and $v_k$ indicates a violated
sample. Results below use $\beta = 0.95$.
 
\subsection{Experimental design}
\label{subsec:cs-design}
 
All models are built in Python with PuLP and solved with CBC. Three disjoint sample sets are used, drawn from the same generating distribution with different seeds. A training set of $N=30$ samples builds the stochastic and distributionally robust models. A validation set of $400$ samples selects the conservatism parameters $\Gamma$ and $\varepsilon$, taking in each case the smallest value of the parameter such that the validation failure rate is at most $0.10$. A test sample of $400$ realizations that were not used in any prior step provides the performance results shown here as out-of-sample performance. The separation between validation and test samples is necessary since evaluation of the parameter from a sample followed by evaluation of this sample will result in an optimistic estimate.

The evaluation is performed by fixing the first-stage decisions $(y,z)$ and solving the second stage problem for every realization. The results include the expectation of the cost and the standard deviation of the cost, the conditional value-at-risk at the $95\%$ level, the average service level and the number of realizations falling below the $95\%$ service level threshold. As the failure rate is estimated from $400$ binary outcomes, it is reported using a Wilson $95\%$ confidence interval; a zero value only means that no failures occurred in the test set, but not necessarily that the true probability is zero.
 
\subsection{Results}
\label{subsec:cs-results}
 
Table~\ref{tab:cs-main} reports the four models on the test set. The
wait-and-see cost, obtained by re-optimizing with perfect knowledge of each
realization, is $18{,}242$. The value of the stochastic solution is therefore
$52$, or $0.27\%$, and the expected value of perfect information is $1{,}349$,
or $6.9\%$.
 
\begin{table}[htbp]
\centering
\caption{Out-of-sample performance on the independent test set, 400 realizations.
Failure is a realization served below the 95\% target; intervals are Wilson 95\%
confidence intervals}
\label{tab:cs-main}
\small
\begin{tabular}{lrrrrrrl}
\hline\noalign{\smallskip}
Model & Fleet & Chg & Mean cost & CVaR$_{95}$ & Std & Service & Failure rate \\
\noalign{\smallskip}\hline\noalign{\smallskip}
Deterministic          & 13 &  8 & 19{,}643 & 26{,}551 & 2{,}418 & 0.965 & 0.235 [0.196, 0.279] \\
Stochastic (SAA)       & 13 &  9 & 19{,}591 & 26{,}555 & 2{,}368 & 0.970 & 0.180 [0.145, 0.221] \\
Robust ($\Gamma=4$)    & 17 & 10 & 21{,}192 & 22{,}834 &    473 & 0.998 & 0.000 [0.000, 0.010] \\
DRO ($\varepsilon=10$) & 15 &  9 & 19{,}874 & 24{,}070 & 1{,}355 & 0.988 & 0.023 [0.012, 0.042] \\
\noalign{\smallskip}\hline
\end{tabular}
\end{table}
 
The first observation concerns what expected cost does not reveal. The four
plans span eight percent in expected cost, from $19{,}591$ to $21{,}192$, while
their failure rates span the interval from zero observed failures to nearly a
quarter of realizations. A study reporting only expected cost would conclude
that the choice of framework hardly matters. The confidence intervals confirm
that the reliability differences are not sampling noise: the interval for the
deterministic plan does not overlap that of any protected plan.
 
The stochastic solution improves on the deterministic one in both dimensions,
but modestly. It bases the same thirteen aircraft with one additional charger,
reduces expected cost by $0.3\%$, and cuts the failure rate from $0.235$ to
$0.180$. The overlap of the two confidence intervals is slight but real, so the
reliability gain should be read as suggestive rather than decisive. This is the
value of the stochastic solution in its usual form, and on this instance it is
small.
 
\begin{figure}[htbp]
\centering
\includegraphics[width=\textwidth]{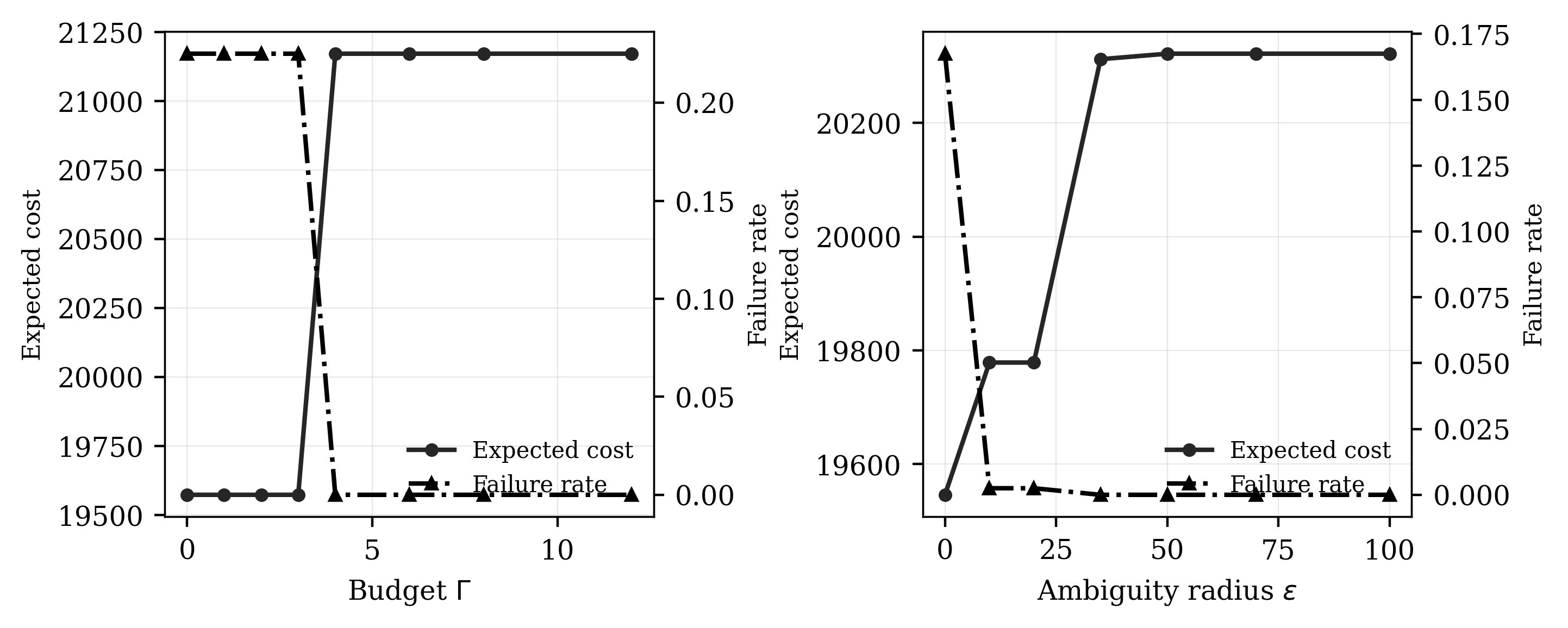}
\caption{Effect of the budget $\Gamma$ and the ambiguity radius $\varepsilon$
on expected cost and failure rate, evaluated on the validation set}
\label{fig:sensitivity}
\end{figure}

The distributionally robust plan is the more striking result. One additional
aircraft and $1.2\%$ more expected cost reduce the failure rate from $0.180$ to
$0.023$, a factor of roughly eight, with non-overlapping intervals. Protection is cost effective in this case since the training data has information that can be used to identify where the demand takes place. This means that the ambiguity radius gives more capacity to those locations than to others. Figure~\ref{fig:sensitivity} shows that the two parameters differ in resolution. Across the whole range $\Gamma \in [0,32]$ the robust model produces only two distinct first-stage plans, switching between $\Gamma=3$ and $\Gamma=4$ and unchanged thereafter, even though its objective value rises smoothly with the budget throughout. The ambiguity radius is finer, moving the fleet from thirteen to fifteen to sixteen aircraft at $\varepsilon = 0$, $10$ and $35$. Integrality is part of the reason: capacity can only move in whole aircraft, so a continuously growing protection term produces a step change in the decision. A planner tuning $\Gamma$ on this instance therefore has little to tune, and the granularity of the available plans should be checked before a conservatism parameter is presented as a dial.
 
The robust plan is the mirror image of the deterministic one. It carries the
highest expected cost, $7.9\%$ above the stochastic solution, and it is the
best of the four on every measure of risk: no observed failures, a standard
deviation of $473$ against $1{,}355$ to $2{,}418$ for the others, and the lowest
conditional value at risk. Robustness converts cost risk into cost level. Two
qualifications apply. The robust model is additionally constrained by
non-adaptability, as noted in Section~\ref{subsec:cs-ro}, so part of its cost
premium is attributable to decision timing rather than to the uncertainty
paradigm. And zero failures in $400$ realizations is consistent with any true
failure probability up to about one percent.
 
\begin{figure}[htbp]
\centering
\includegraphics[width=0.8\textwidth]{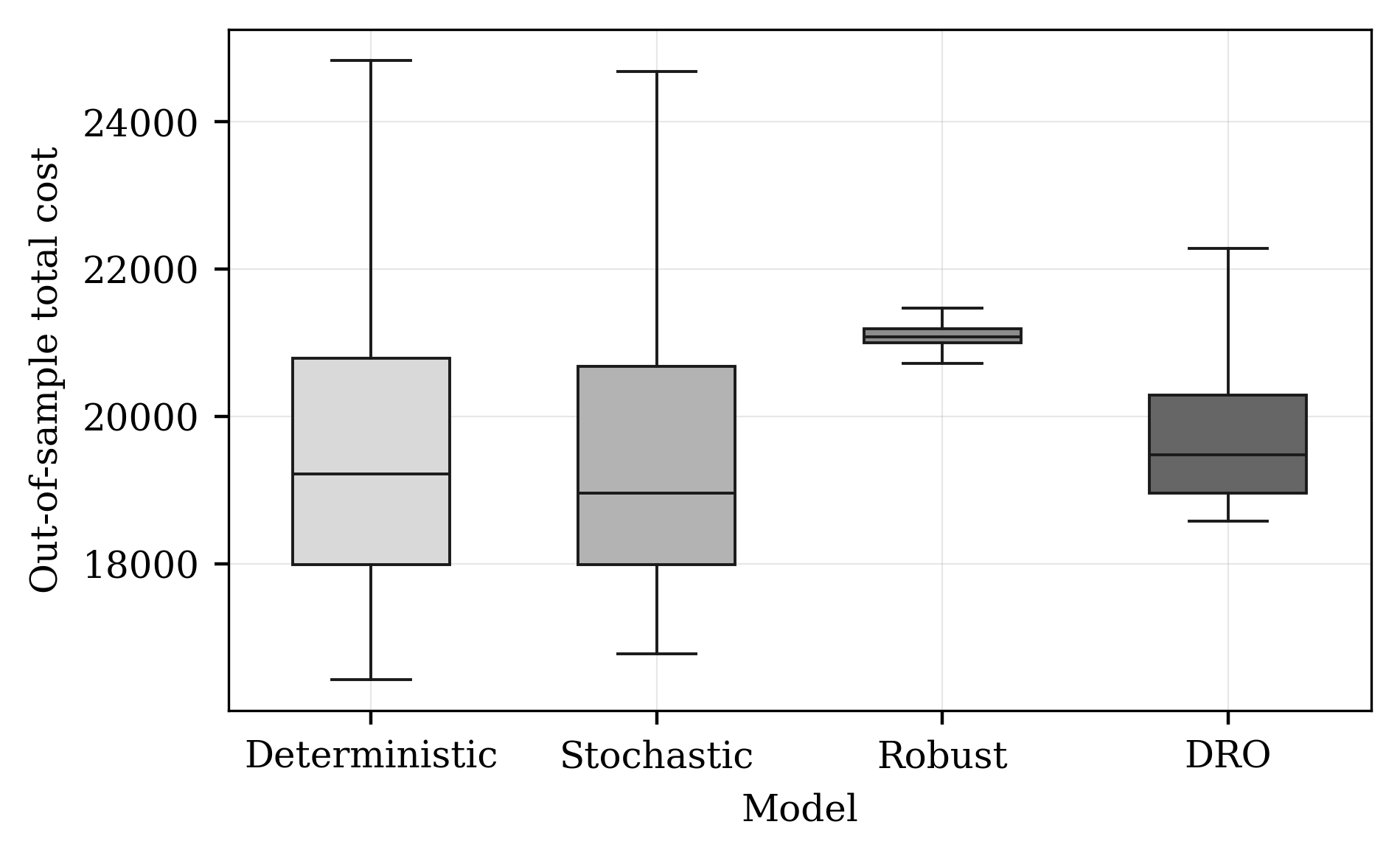}
\caption{Out-of-sample distribution of total cost for the four models, 400 test
realizations. Boxes span the interquartile range}
\label{fig:dist}
\end{figure}

\begin{figure}[htbp]
\centering
\includegraphics[width=0.85\textwidth]{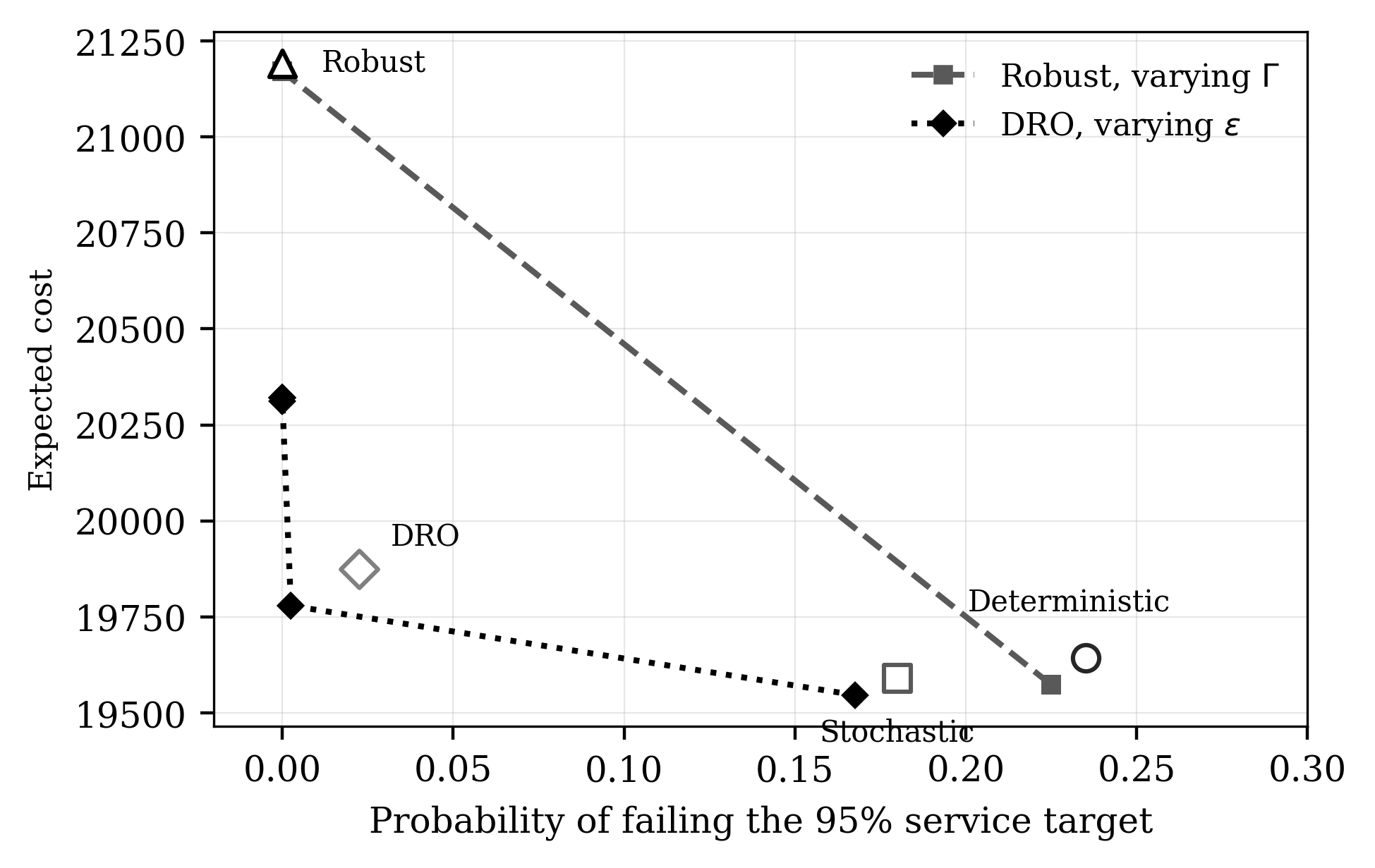}
\caption{Expected out-of-sample cost against the probability of failing the
95\% service target. Markers show the four models; the curves trace the robust
and distributionally robust frontiers as $\Gamma$ and $\varepsilon$ vary}
\label{fig:frontier}
\end{figure}

Figures~\ref{fig:dist} and~\ref{fig:frontier} show the cost distributions and
the frontiers traced by $\Gamma$ and $\varepsilon$.
 
\subsection{Risk aversion within the stochastic framework}
\label{subsec:cs-cvar}
 
The weak reliability of the stochastic plan is a property of its objective, not
of stochastic programming. Minimizing an expectation says nothing about
dispersion, and the shortfall penalty is linear, so trimming capacity and
paying for occasional shortfalls is genuinely cheaper on average. Replacing the
expectation with a convex combination of expected cost and conditional value at
risk, using the representation in~\eqref{eq:cvar}, keeps the same two-stage
model and the same scenario set while changing what is optimized.
Table~\ref{tab:cs-cvar} reports the effect.
 
\begin{table}[htbp]
\centering
\caption{Mean-CVaR stochastic model on the test set. Weight $w$ places
$(1-w)$ on expected cost and $w$ on CVaR$_{95}$}
\label{tab:cs-cvar}
\small
\begin{tabular}{lrrrrl}
\hline\noalign{\smallskip}
$w$ & Fleet & Mean cost & CVaR$_{95}$ & Service & Failure rate \\
\noalign{\smallskip}\hline\noalign{\smallskip}
0.00 & 13 & 19{,}591 & 26{,}555 & 0.970 & 0.180 [0.145, 0.221] \\
0.25 & 15 & 19{,}799 & 24{,}219 & 0.985 & 0.028 [0.015, 0.049] \\
0.50 & 15 & 19{,}799 & 24{,}219 & 0.985 & 0.028 [0.015, 0.049] \\
1.00 & 16 & 20{,}367 & 23{,}503 & 0.993 & 0.008 [0.003, 0.022] \\
\noalign{\smallskip}\hline
\end{tabular}
\end{table}
 
A quarter weight on the tail cuts the failure rate from $0.180$ to $0.028$ for
$1.1\%$ more expected cost, and full weight reaches $0.008$ for $4.0\%$. Most
of the reliability available to the robust and distributionally robust models
is therefore obtainable inside the stochastic framework, provided the objective
expresses risk aversion. The distinction that matters is between risk-neutral
and risk-averse objectives, not between stochastic programming and its
alternatives.
 
\subsection{Sensitivity and stability}
\label{subsec:cs-sensitivity}
 
Two checks bear on how far the results depend on arbitrary choices.
 
The shortfall penalty governs the risk-neutral solution directly. Raising $p$
from $600$ to $2{,}500$ moves the stochastic fleet from twelve to fifteen
aircraft and the test failure rate from $0.412$ to $0.013$. The poor
reliability of the risk-neutral plan at the baseline penalty is therefore a
statement about the assumed cost of an unserved passenger, and an operator who
prices service failure higher will obtain a more reliable plan from the same
model. The qualitative pattern across frameworks is unchanged over this range.
 
Sample dependence is limited. Across five independent training seeds at $N=30$
and $N=60$, the stochastic model selects thirteen aircraft in all ten runs,
with nine or ten chargers and test failure rates between $0.080$ and $0.180$.
The first-stage decision is thus stable with respect to the training sample,
while the reliability it delivers varies by a factor of about two, which is
itself an argument for evaluating on held-out data rather than trusting a
single fit.
 
\subsection{Reliability imposed as a constraint}
\label{subsec:cs-feasibility}
 
Table~\ref{tab:cs-chance} reverses the question and asks for the cheapest plan
meeting a $95\%$ service requirement in all but a fraction $\eta$ of training
samples.
 
\begin{table}[htbp]
\centering
\caption{Chance-constrained model, $\beta = 0.95$, evaluated on the test set}
\label{tab:cs-chance}
\small
\begin{tabular}{lrrrl}
\hline\noalign{\smallskip}
$\eta$ & Fleet & Chargers & Mean cost & Test violation rate \\
\noalign{\smallskip}\hline\noalign{\smallskip}
0.50 & 13 & 9 & 19{,}591 & 0.180 [0.145, 0.221] \\
0.20 & 13 & 9 & 19{,}591 & 0.180 [0.145, 0.221] \\
0.10 & 13 & 9 & 19{,}591 & 0.180 [0.145, 0.221] \\
0.05 & 13 & 9 & 19{,}584 & 0.182 [0.147, 0.224] \\
0.00 & 15 & 8 & 19{,}799 & 0.028 [0.015, 0.049] \\
\noalign{\smallskip}\hline
\end{tabular}
\end{table}
 
The in-sample guarantee does not transfer. Permitting violations in at most ten
percent of the thirty training samples produces a violation rate of $0.180$ on
held-out data, and tightening the budget to five percent changes nothing,
because the binding constraint at these levels is the sample rather than the
requirement. Only the hard requirement at $\eta=0$ produces a materially
different plan. With thirty samples the model fits the observed set rather than
the distribution behind it, which is the failure that motivates distributional
robustness. Moving from $\eta = 0.10$ to $\eta = 0$ costs $1.1\%$ in expected
cost and reduces the violation rate from $0.180$ to $0.028$. That figure is the
price of reliability on this instance, and it is the quantity a planner should
be asked to accept or reject.

\section{Comparative Assessment and Practical Guidance}
\label{sec:comparison}
 
The frameworks developed above are not competitors to be ranked once. Each
answers a different question, and which question is the right one depends on
what data exists and what the operator is accountable for. This section sets
out the basis for choosing among them, draws the conclusions the case study
supports, and states what a planner should be given rather than a single
recommended plan.
 
\subsection{Assumptions, data requirements, and problem growth}
\label{subsec:comp-assumptions}
 
Table~\ref{tab:framework-comparison} summarizes the frameworks along the
dimensions that determine applicability.
 
\begin{table}[htbp]
\centering
\caption{Comparison of uncertainty modeling frameworks for UAM planning}
\label{tab:framework-comparison}
\small
\begin{tabular}{p{2.1cm}p{2.6cm}p{2.4cm}p{2.2cm}p{3.1cm}}
\hline\noalign{\smallskip}
Framework & Information required & Protects against & Problem growth & Principal limitation \\
\noalign{\smallskip}\hline\noalign{\smallskip}
Deterministic
 & Point forecast
 & Nothing
 & Baseline
 & Optimistically biased; no margin \\
Stochastic (SAA)
 & Distribution or sample
 & Average outcome
 & Linear in scenarios
 & Silent on dispersion; needs credible distribution \\
Mean-CVaR
 & Distribution or sample, risk level
 & Average and tail
 & Linear in scenarios
 & Risk weight requires calibration \\
Chance-\newline constrained
 & Distribution or sample, target
 & Frequency of failure
 & Binary per scenario
 & In-sample guarantee need not transfer \\
Robust\newline (budgeted)
 & Nominal value and range
 & Worst case in a set
 & Linear in uncertain terms
 & No protection outside the set; conservative if static \\
Distributionally robust
 & Sample plus radius
 & Worst nearby distribution
 & Quadratic in sample
 & Radius requires calibration \\
\noalign{\smallskip}\hline
\end{tabular}
\end{table}
 
Three distinctions in the table do most of the work. The first is what the
framework asks the modeler to supply. A distribution is a strong assumption for
a service that has never operated, whereas a range is often defensible from
engineering limits or regulatory bounds; requiring less is an advantage when
less is known. The second is what the resulting guarantee covers. Stochastic
programming makes a statement about averages, mean-CVaR about averages and
tails, chance constraints about frequencies, robust optimization about a set,
and distributionally robust optimization about a neighborhood of an estimate.
Substituting one guarantee for another is the most common error in applied
work. The third is growth. Only the sample-based models grow with the fidelity
of the uncertainty description, which is why Section~\ref{sec:computation}
matters more for them.
 
Two considerations cut across the table. The two-stage structure assumed by
stochastic and distributionally robust models presumes that operational
decisions may adapt after observation; where institutional constraints fix both
strategic and operational choices in advance, a single-stage formulation is the
honest representation, and a two-stage model will overstate how well the plan
performs \citep{guo2025planning}. And a static robust formulation restricts
adaptability in a way the other models do not, so a comparison that includes one
is not measuring the uncertainty paradigm alone.
 
\subsection{Cost, reliability, and conservatism trade-offs}
\label{subsec:comp-tradeoffs}
 
Four observations from Section~\ref{sec:case-study} are worth carrying forward,
with different degrees of confidence attached to each.
 
Expected cost is a weak discriminator. The value of the stochastic solution is
$0.27\%$ and the four plans span eight percent in expected cost, while their
failure rates range from no observed failures to nearly a quarter of
realizations. The expected value of perfect information, at $6.9\%$, is larger
than the spread between the plans, meaning that better forecasting would be
worth more than any choice among these models on average performance alone.
A study reporting only expected cost would conclude that the framework hardly
matters, and would miss where the models actually differ.
 
Risk neutrality, not stochastic programming, is what leaves reliability on the
table. Placing a quarter of the objective weight on conditional value at risk
reduces the failure rate from $0.180$ to $0.028$ for $1.1\%$ more expected
cost, without leaving the two-stage stochastic framework or changing the
scenario set. Most of the reliability available from the robust and
distributionally robust models is therefore reachable by changing the
objective rather than the paradigm. This is the single most useful practical
finding in the case study.
 
Protection converts cost risk into cost level. The robust plan carries the
highest expected cost and roughly a fifth of the cost standard deviation of the
least protected plan, together with the lowest conditional value at risk and no
observed service failures. The pattern recurs elsewhere: risk-averse vertiport
siting cuts the probability of loss while lowering average profit
\citep{gottschalg2026vertiport}, and comparing resilience strategies under a
two-stage stochastic model shows capacity provision trading directly against
service-level degradation \citep{mirzaee2024comparing}.
 
The comparison between robust and distributionally robust optimization is the
one requiring most care. On this instance the distributionally robust plan buys
reliability at a better rate, reducing the failure rate roughly eightfold for
$1.2\%$ additional cost, whereas the robust plan spends $7.9\%$ to eliminate
observed failures altogether. The two are not interchangeable: the confidence
intervals for their failure rates do not overlap, so the robust plan is
genuinely the more reliable of the two, not merely the more expensive. Neither result should be generalized. The rate at which the distributionally robust model converts cost into reliability depends on the training sample being representative, and the robust plan is additionally handicapped by non-adaptability, so part of its premium reflects decision timing rather than the uncertainty paradigm.
 
A methodological point follows from the last observation and applies to any
comparison of this kind. Conservatism parameters differ in granularity. On this
instance the ambiguity radius moves the fleet through three distinct plans while
the robust budget produces only two across its entire range, because a
continuously increasing protection term meets an integer capacity decision. A
parameter that cannot be tuned finely should not be presented to a planner as
though it can.
 
\subsection{Choosing and calibrating an approach}
\label{subsec:comp-guidance}
 
The selection question reduces to two prior questions. Is a distribution
credible for the parameter in question, and does the operator answer for
average performance or for the frequency and severity of failures?
 
Where an operating history exists and the concern is average performance,
stochastic programming is appropriate, and its diagnostics should be reported
alongside it. Where the concern extends to the tail, the first move should be to change the objective rather than the framework, since a mean-CVaR formulation retains the same model and scenario set. In situations where only the bounds can be defended, or a very demanding requirement needs to be met, robust optimization is the ideal tool, with a customizable model in cases where the decision-making process is indeed flexible. Where a sample exists but is small enough that the estimated distribution is not to be trusted, distributional robustness is designed for exactly that case \citep{mohajerin2018data}.
 
Calibration is important because $\Gamma$ and $\varepsilon$ parameters are not commensurate; moreover, neither of them is associated with any default value. The proper process has three stages: model construction on the training data set, selection of the parameter on a separate validation set as the smallest number satisfying the reliability requirement, and performance evaluation on a third data set which was kept out of use in all previous stages. It is very tempting to omit the third stage, and it does provide overly optimistic results because the parameter is chosen specifically for good performance on that data set. The process yields not a single number but a curve, and the curve is the deliverable.

It implies the way the results should be communicated. An official who is asked to approve not thirteen but fifteen aircraft cannot make use of the ambiguity radius, but can evaluate the statement that additional two aircraft raise the expected cost by one percent and cut the probability of missing the service target from about one realization in six to one in forty. There are four recommendations for presenting the results. Communicate not the point but the frontier. Present the performance on the data not used in any previous stage. Attach confidence intervals to estimated failure probabilities, since a count of zero in four hundred realizations is consistent with a true rate near one percent, and explain the decision criterion since the plan that is optimal in terms of expected cost is far from optimal in terms of tail risk, and vice versa.

\section{Summary}
\label{sec:summary}

Urban air mobility asks planners to commit capital before the conditions
governing its use are known. Fleets are sized, vertiports sited, and chargers
installed years ahead of any operating record, under demand that cannot be
observed, weather that resolves hours in advance, and energy consumption that
depends on missions not yet flown. Deterministic optimization answers this
badly in the setting examined here, because it drives solutions to the boundary
of the feasible region and produces plans with no operational slack.
 
The three frameworks treated here are best understood as three answers to one
question. Written as a single template, they differ in how the second-stage
cost is aggregated over uncertainty. Stochastic programming takes an expectation and requires a credible distribution. Robust optimization takes a
worst case over a set and requires only a range. Distributionally robust
optimization takes a worst case over a family of distributions near an
empirical estimate, and requires a sample together with a judgment about how far the truth may lie from it. The constraint set, the operating costs, and the first-stage feasible region are shared, so a model built for one framework can be converted to another without being rebuilt. Choosing among them is a question about available information and accountability, not about which method is superior.
 
The case study makes the consequences measurable on a single instance solved
several ways, with parameters selected on one held-out sample and performance
reported on another. Its central finding is that expected cost barely separates
the plans while reliability separates them sharply: the value of the stochastic
solution is under half a percent and the plans span eight percent in expected
cost, yet the probability of missing a service target ranges from no observed
failures to nearly a quarter of realizations. Two further results follow. The
weak reliability of the risk-neutral plan is a property of its objective rather
than of stochastic programming, since placing a quarter of the objective weight
on conditional value at risk reduces the failure rate roughly sixfold for one
percent more expected cost. And protection converts cost risk into cost level:
the robust plan carries the highest expected cost together with the lowest
dispersion, tail cost, and worst-case shortfall. Whether that exchange is worth
making is a decision for the operator, which is why the deliverable of an
uncertainty-aware study is a cost--reliability frontier rather than a single
recommended plan.
 
Three problems remain open, and each follows from a limitation visible in the
work above rather than from the wider agenda.
 
Every formulation in this chapter treats uncertainty as exogenous, yet UAM
demand depends on the network being planned. Vertiport placement determines
access times, access times determine mode choice, and mode choice is the demand
the plan was sized for. Embedding a choice model inside the optimization loop
captures this at the cost of coupling the scenario set to the decision, and the
properties of the resulting problem, including whether familiar guarantees
survive, are not well understood.
 
The robust results reported here are static, with operational decisions fixed
before demand is observed, while the stochastic and distributionally robust
models adapt. Part of the cost gap between them is the genuine price of
reliability and part is an artifact of that asymmetry. Affinely adjustable
formulations are the standard remedy, but their behavior on UAM problems, where
aircraft flow, charging, and vertiport capacity interact, has not been
established, and the size of the artifact is therefore unknown.
 
Calibration of conservatism remains unresolved for small samples. The
tractable formulations available for realistic problem sizes often restrict the
ambiguity set in ways that weaken the guarantees motivating the approach, and a
radius chosen for theoretical coverage is generally more conservative than one
selected by cross-validation. The two disagree most precisely when data are
scarcest, which is the regime a new service occupies. Neither the size of that
gap nor the conditions under which one criterion should be preferred is
currently characterized for problems of this kind.

\bibliographystyle{spbasic}
\bibliography{references}

\end{document}